\documentclass[a4paper,12pt]{amsart}
\usepackage[margin=1in, top=1.5in, bottom=1.5in]{geometry}
\usepackage{amsmath,amssymb,amsfonts,epsfig, comment, mathtools}
\providecommand{\cal}{\mathcal}   
\usepackage[matrix,arrow,curve]{xy}
\usepackage{nicematrix}

\usepackage{svg}
\setsvg{
    inkscape = inkscape -z -D 
}

\usepackage{multicol}
\usepackage[normalem]{ulem}

\usepackage{xcolor}
\definecolor{linkblue}{rgb}{0,0.25,0.5}
\definecolor{citegreen}{rgb}{0,0.5,0}
\usepackage{hyperref}
\hypersetup{colorlinks=true, linkcolor=linkblue, citecolor=citegreen}

\let\oldtocsubsection\tocsubsection
\renewcommand{\tocsubsection}[2]{\hspace{1em}\oldtocsubsection{#1}{#2}}
\usepackage{graphicx}
\graphicspath{ {./Images/} }

\usepackage{mathtools}

\usepackage[parfill]{parskip}

\makeatletter
\renewcommand{\section}{\@startsection{section}{1}{\z@}%
  {1.5\linespacing \@plus .5\linespacing}
  {.75\linespacing}
  {\normalfont\scshape\centering}}
\renewcommand{\subsection}{\@startsection{subsection}{2}{\z@}%
  {\linespacing \@plus .3\linespacing}
  {.5em}
  {\normalfont\bfseries}}
\makeatother

\date{}

\usepackage{bbm}

\def\C{{\mathbb C}}

\def\Z{{\mathbb Z}}

\def\cC{{\cal C}}

\def\cF{{\cal F}}

\def\cM{{\cal M}}

\def\cR{{\cal R}}

\newcommand\restr[2]{{
  \left.\kern-\nulldelimiterspace 
  #1 
  \vphantom{\big|} 
  \right|_{#2} 
  }}

\newtheorem{theorem}{Theorem}
\newtheorem{lemma}{Lemma}

\newtheorem{proposition}[theorem]{Proposition}
\newtheorem{corollary}[theorem]{Corollary}

\theoremstyle{definition}   
\newtheorem{remark}[theorem]{Remark}
\newtheorem{example}[theorem]{Example}
\newtheorem{definition}{Definition}

\theoremstyle{plain}        

\newcommand{\sig}[1]{\ensuremath{\sigma_{#1}}} 
\newcommand{\sigsi}[1]{\ensuremath{\sigma_{#1}^{s_{#1}}}} 

\newcommand{\inv}[1]{\ensuremath{{#1}^{-1}}}

\newcommand{\Rbb}{\mathbb R}

\newcommand{\inter}{\text{int}}
\newcommand{\id}{\text{id}}

\begin{document}

\title{Special Diagonal Braids: Geometric Realisations and Non-Splitting}

\author{Senja Barthel}
\address{Department of Mathematics, Faculty of Science, Vrije Universiteit Amsterdam, Amsterdam, Netherlands}
\address{Amsterdam Sustainability Institute, Vrije Universiteit Amsterdam, Amsterdam, Netherlands}
\email{}
\thanks{This publication is part of the project Topological study of molecular braids with file number OCENW.M.21.055 financed by the Dutch Research Council (NWO) under the grant https://doi.org/10.61686/KJAYF68269.}

\author{Riya Dogra}
\address{Department of Mathematics, Faculty of Science, Vrije Universiteit Amsterdam, Amsterdam, Netherlands}
\email{r.dogra@vu.nl}



\begin{abstract}
    We study special diagonal braids which are the quasitoric braids obtained from the full twist by changing the same crossings in each of its factor. They arise from $1$-periodic entanglements in $\Rbb^3$ that model molecular braids in some metal-organic frameworks (MOFs). They consist of $n$ infinite molecular strands interwoven around a common axis. We show that one period determines a braid in $B_n$, well defined up to conjugacy and that special diagonal braids are exactly the braids of entanglements with congruent strands that are permuted in a cycle by the shortest translation preserving the entanglement and which have a vertical projection with $n(n-1)$ crossings per period, the smallest possible number. We show that for $n>3$ no non-trivial diagonal braid is Brunnian and for $n=3$, the Brunnian special diagonal braids are the two Borromean braids. We then prove that every non-zero power of a braid that closes to a knot is non-split, in particular, special diagonal braids are non-split.  
\end{abstract}

\maketitle
{\setlength{\parskip}{0pt}\tableofcontents}   
    \section{Motivation}
    The braids studied in this paper come from certain periodic entangled structures in reticular chemistry. The principal objects of study of this field are metal-organic frameworks (MOFs), which are crystalline porous frameworks consisting of polynuclear metal clusters joined together by organic linkers~\cite{ReticularChemistryBook}. Their development was recognised by the 2025 Nobel Prize in Chemistry, awarded to Kitagawa, Robson and Yaghi~\cite{nobelpressrelease}. Entangled structures are common in these materials, and their occurrence in structural databases has been studied systematically in~\cite{interpenetratingnets1998}\cite{interpenetratingnetworkssystematicPARTONE}\cite{proserpioetalMAINPROSE}. Alexandrov, Blatov and Proserpio develop a combinatorial method to classify Hopf-type entanglements within catenated rings of interpenetrated networks in~\cite{proserpioalexandrovtopologicalclassification}, and Evans, Robins and Hyde construct periodic entanglements geometrically in~\cite{myffanyperiodicentanglement1}. We study entangled structures that are periodic in one dimension in which several infinite molecular strands interweave around one another along a common axis forming the so called periodic piecewise linear braided entanglements of our paper. Molecular braids of this kind have been obtained in metal-organic frameworks with examples involving three, five and six strands in~\cite{molecularbraidsinMOFs}. One period of such a structure can be represented by a mathematical braid on $n$ strands. From a chemical perspective Liu, O'Keeffe, Treacy and Yaghi argue that woven molecular structures are most appropriately described by considering segments joined at corners~\cite{liukeeffetreacyandyaghioriginalmodel}. Our piecewise linear model follows this recommendation. It is very peculiar that in these structures, different molecular strands have at most weak bonds in them, so the reason that they stay together is topological, that is, the strands have nontrivial entanglement.  

    Thus several questions exist for periodic braided structures; which ones exist for a given number of strands and a given symmetry, if their entanglement is identical and whether the `braiding' allows the structure to stay non-split etc. Studying the periodic unit via braids brings these questions into the braid group and connects the description of the physical structure with algebraic questions that can be studied independently of a particular realisation. We answer these questions for special diagonal braids that model translational strand-transitive braids.

\section{Introduction}
    Diagonal and special diagonal braids lie at the intersection of several algebraic families. Let $B_n$ be the braid group on $n$ strands with Artin generators $\sigma_1, \dots, \sigma_{n-1}$ and let $\delta=\sigma_1\sigma_2 \dots \sigma_{n-1}$. The closure of $\delta^m$ is the torus link $T(n,m)$ and $\delta^n=\Delta^2_n$ is the full twist that generates the center $Z(B_n)$ for $n\geq 3$. Changing crossings of $\delta^m$ gives the quasitoric braids of type $(n,m)$ of Manturov~\cite{Quasitoricbraidsmanturov} that are given by taking the product of $m$ diagonal factors on $n$ strands where a factor has the form,
    \[
        F_s=\sigsi{1}\sigsi{2}\dots \sigsi{n-1}, \qquad s\in \{\pm1\}^{n-1}.
    \]
    In the diagram of $F_s$, the leftmost strand runs diagonally across the other strands, crossing each of them exactly once with signs $s_1,\dots,s_{n-1}$. Every factor $F_s$ induces the same $n$-cycle permutation on its endpoints as $\delta$.
     \begin{figure}[h]
                    \centering
                                \includesvg[svgpath = images/, width = 0.4\textwidth]{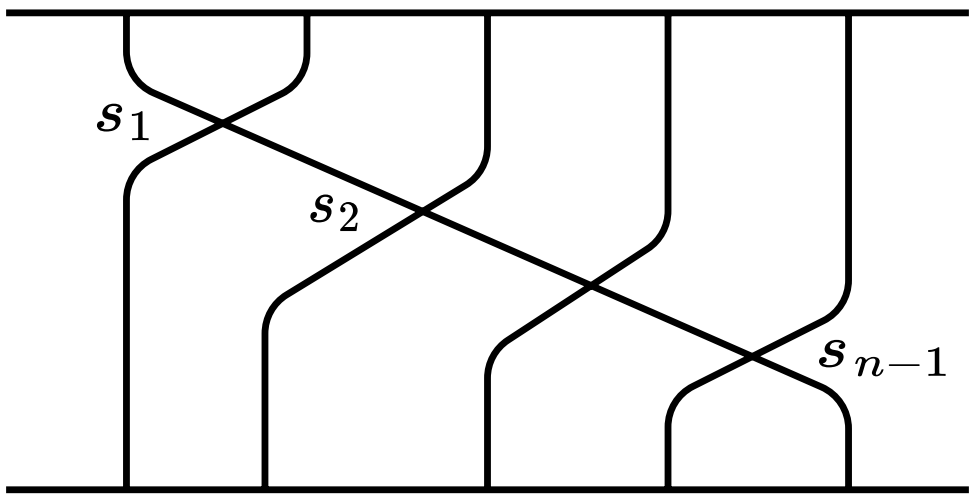}
                                \caption{Projection of a diagonal factor $F_s$}
                                \label{fig:diagonalfactor}\par
    \end{figure}
    Quasitoric braids form the subgroup of braids whose induced endpoint permutation is a power of this $n$-cycle. Manturov proved that every link is the closure of a quasitoric braid~\cite{Quasitoricbraidsmanturov}. Our diagonal braids are the quasitoric braids of type $(n,n)$ and special diagonal braids are those where each factor in the product is the same, $b_s=F^n_s$. These braids are pure, their diagrams are a generalised version of the diagram of $\Delta^2_n$. If every sign of a sign sequence $s\in \{\pm1\}^{n-1}$ is equal, then $b_s=\Delta^{\pm2}_n$. With equal factors, the closure of $F_s^m$ is the spiral link $S(n,m,s)$ of Brothers et al.~\cite{SpiralKnotsOG}. Spiral links generalise the torus links (those with constant sign sequence $s$) and contain the weaving links in~\cite{weavingknots} and the lemniscate links in~\cite{lemniscateknots}. Special diagonal braids give the case $m=n$ whose closures are links with $n$ unknotted components.

    \subsection{Main results}
    In this paper, special diagonal braids arise from infinite entangled structures that are periodic in one direction, discussed in Section~(\ref{sec:periodicbraidedentanglements}). An entanglement $E$ on $n$ strands with axis $L$ is a union of $n$ pairwise non-intersecting piecewise linear strands and it is invariant under translations along $L$ (Definition~\ref{def:entanglement}). One period of $E$ is a geometric braid depending on the choice of a cut point and a marking moves the representative of an entanglement to a fixed reference configuration and gives a braid $\beta_E \in  B_n$. Our first main result makes the conjugacy class of $\beta_E$ and invariant of the entanglement $E$;

    \textbf{Theorem A} (\ref{prop:braidofanobject}) For a fixed cut and marking, $\beta_E$ does not depend on the isotopy that extends the motion of the strands and its conjugacy class depends neither on the cut nor on the marking. Enatnglements related by an orientation preserving rigid motion that maps axis to axis preserving its orientation, have conjugate braid representatives.

    For \emph{equistrand entanglements}~(Definition~\ref{def:equistrandentanglement}) which consist of rigidly identical strands, that is, they are images of each other under isometries of $\Rbb^3$, we perform a slab decomposition of the periodic unit~(Definition~\ref{def:slabdecomposition}). If all slabs permute the strands by the same $n$-cycle and have $n(n-1)$ crossings in total, then the entanglement is \emph{uniform}~(Definition~\ref{def:uniformity}), and its braid is conjugate to a diagonal braid (Theorem~\ref{thm:unidiag}). This result uses Lemma~\ref{lem:minlay} that says that the conjugacy class of a diagonal braid does not depend on the order in which the generators appear in each diagonal factor.
    
    The second main result as follows gives a characterisation of the word type of highly symmetric equistrand entanglements, in particular, those with strands related by a transitive translational symmetry of the entanglement.

    \textbf{Theorem B} (\ref{cor:sdbsimpleequivalence}) Let $n\geq 2$. A braid $b\in B_n$ is conjugate to a special diagonal braid if and only if $b$ is conjugate to $\beta_E$ for an equistrand entanglement $E$ on $n$ strands such that the least positive translation along $L$ preserving $E$ permutes its strands cyclically and some vertical projection of $E$ has $n(n-1)$ crossings per period. Every special diagonal braid is realised by an entanglement whose strands are vertical translates of a single strand.

    This is Corollary~\ref{cor:sdbsimpleequivalence} that combines Theorem~\ref{thm:SDBcharacterisation} and Theorem~\ref{thm:diamondparametrisationofSDBs}. Under the translation hypothesis, $n(n-1)$ is the minimum number of crossings per period by Lemma~\ref{lem:minimalcrossingundertransitivity}. If all crossings have the same sign, then  $\beta_E=\Delta^{\pm2}_n$ (Theorem~\ref{thm:SDBcharacterisation}), a geometric form of the square of the Garside element.

    A braid is split if it is conjugate into a subgroup generated by all but one generator~\cite{splithhumphries}. For braids on $n$ strands that induce an $n$-cycle on its endpoints, it is easy to see that they can never be split. Every knot is the closure of such a braid. Links with $k$ components arise from closures of braids with permutations that are not $n$-cycles, in particular, the permutation splits into $k$ cycles. Thus, the previous argument fails for such cases. We prove the following.

    \textbf{Theorem C}~(\ref{thm:generalnonsplit}) Let $n\geq 2$ and let $d\in B_n$ be a braid whose induced permuatation is an $n$-cycle. Then $d^m$ is non-split for every $m\neq0$. In particular, every special diagonal braid is non-split.

    This is Theorem~\ref{thm:generalnonsplit} and it is not specific to special diagonal braids. Up to conjugacy, the braid $d$ of this result is a quasitoric braid of type $(n,q)$ where $\gcd(n,q)=1$. Every knot is the closure of such a braid~\cite{Quasitoricbraidsmanturov}. In terms of spiral links, we show that the closure of $F_s^m$ for any $m\neq 0$ is non-split. The case of $d^{nk}$ is the most involved one. It is a pure braid, so the permutation gives no obstruction and by Corollary~\ref{cor:distinctimpliescounting}, many of them have pairwise unlinked strands so linking numbers do not suffice either. Our proof uses splitting curves. If $d^m$ was split then it would fix disjoint curves around two disjoint sets of punctures (strands)~(Lemma~\ref{lem:splitisred}) and it would not be periodic (Theorem~\ref{thm:perisnonsplit}). Its canonical reduction system~\cite{BirLubMcCarthy}, equal to that of $d$, would then be non-empty and mutually disjoint from the splitting curves. The outermost curves of this system together enclose all the punctures in `tubes' that are permuted cyclically by $d$. In particular, each tubes curve lies on one side of the splitting curve, that is, they are not intersecting and not nested. The external braid on the tubes fixes a splitting curve so it is periodic \cite{BirLubMcCarthy},\cite{GonzalesMenesesandWiest},\cite{BasicresultsBGs}. Taking a non-zero power of it gives a power of the full twist in which tubes on opposite sides are linked~\ref{lem:externallinking}, which is a contradiction. The proof uses Nielsen-Thurston theory and linking numbers. Other potential routes to Theorem C use parabolic closures in Artin Groups~\cite{parabolicroutetononsplitness} which uses Garside theory and Stallings' theorem for the special diagonal case~\cite{Stallingsroutetosplitness}.

    \subsection{Acknowledgements}
        We thank Stavroula Makri and Alba Sendón Blanco for helpful and inspiring discussions.
        
    \subsection{AI Statement}
        All results and proofs in this paper are the authors' own. Most of the research in this article was conducted before the increase of mathematical capabilities of LLMs. Since the name `special diagonal braids' is our own, AI tools were used to search for similar objects under varying names across different mathematical fields. This helped us identify potential alternative routes to prove Theorem~C and they are mentioned in the introduction. Claude was used to review the content of the paper before submission and identify redundancies to improve the structure.

\section{Preliminaries}\label{sec:prelims}
    
    We recall the descriptions of the braid group used throughout the article and fix some conventions. This section closely follows the excellent survey on braids by Birman and Brendle~\cite{BirmanBrendleBraids}, see also~\cite{DaleRolfsentutorialonbraidgroups},\cite{FoxNeuwirthBraidGroups}.
        
    The braid group $B_n$ on $n$-strands was first defined by Emil Artin in his foundational work~\cite{OGArtin}. We use this presentation recorded in the following definition throughout the article.
    
    \begin{definition}[Braid Group]\label{def:artinbraidgroup}
        For $n\geq 1$, the braid group on $n$ strands, $B_n$ is generated by the Artin generators $\sigma_1, \sigma_2, \hdots, \sigma_{n-1}$, subject to the relations\\
        \begin{align*}
            \sigma_i \sigma_j &= \sigma_j \sigma_i, && |i-j| \geq 2, \tag{A1}\label{eq:A1}\\
            \sigma_i \sigma_{i+1} \sigma_i &= \sigma_{i+1} \sigma_{i} \sigma_{i+1}, && 1\leq i \leq n-2. \tag{A2}\label{eq:A2}\\
        \end{align*}
    \end{definition}
    The relation~(A1) is called far commutativity and (A2) is the braid relation. We write $a\sim b$ if $a$ and $b$ are conjugate in $B_n$.

    \subsection{Geometric braids and diagrams}

\begin{figure}[h]
                    \centering
                                \includesvg[svgpath = images/, width = 0.4\textwidth]{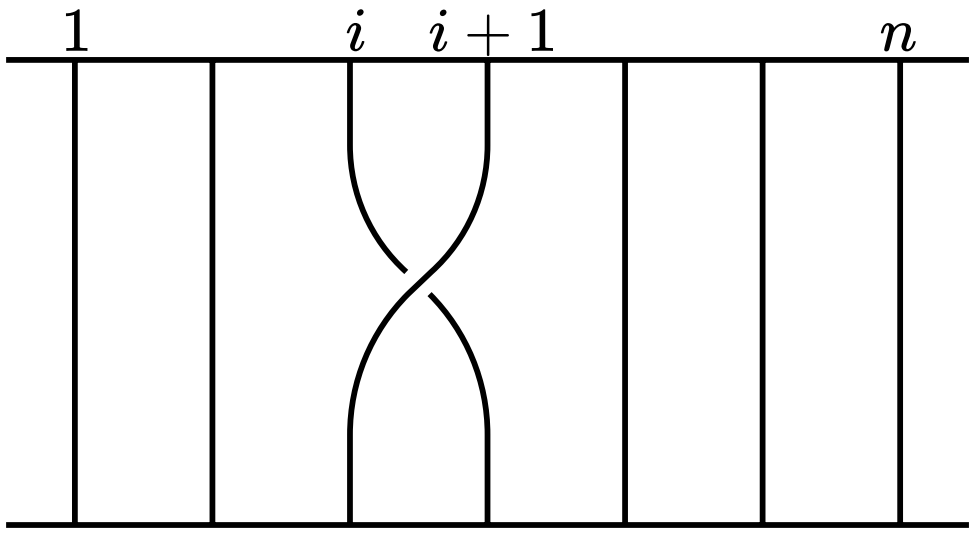}
                                \caption{Artin generator $\sigma_i$}
                                \label{fig:generator}\par
    \end{figure}

    Let $D\subset \Rbb^2$ be a closed disk centered at the origin and let $P\subset \inter D$ be $n$ distinct points on the $x$-axis, labelled $1,\dots,n$ from left to right. Call this the \textit{reference configuration} of $n$ points. A \textit{geometric braid} is a union of $n$ disjoint paths in $D\times [0,1]$, each of which meets every horizontal disk $D\times \{z\}$ in exactly one point. The braid has endpoints $P \times \{0\}$ and $P \times \{1\}$. Geometric braids between other configurations of $n$ points and height intervals are defined in the same way. Two geometric braids are equivalent if they are related by an ambient isotopy of $D\times [0,1]$ that fixes the boundary pointwise and preserves each horizontal disk $D\times \{t\}$ setwise. A braid is read from top to bottom and the product of two braids $ab$ is $b$ placed on the bottom of $a$. Geometric braids are naturally studied via their diagrams. The \textit{vertical projection} of a geometric braid is its image under $(x,y,z)\mapsto (x,z)$ and since a braid has finitely many crossings, a vertical projection with crossing signs is a diagram of the braid. A standard generator $\sigma_i$ of $B_n$ consists of one crossing of the strand in position $i$ crossing under the strand in position $i+1$ and the other strands are straight, see Figure~\ref{fig:generator}. Its inverse $\sigma_i^{-1}$ has strand $i$ crossing over strand $i+1$. Reading a braid diagram from top to bottom, a crossing of a diagram is positive, with sign $+1$ if the strand starting on the left passes under the other strand, and a crossing is negative, with sign $-1$ if the left strand passes over the other one, see Figures~\ref{fig:poscross} and~\ref{fig:negcross}.
    \begin{figure}[h]
                        \centering
                        
                        \begin{multicols}{2}
                            \includesvg[svgpath = images/, width = 0.15\textwidth]{PosCross}
                            \caption{Positive crossing $(+1)$}
                            \label{fig:poscross}\par
                            \includesvg[svgpath = images/, width = 0.15\textwidth]{NegCross}
                            \caption{Negative crossing $(-1)$}
                            \label{fig:negcross}\par
                        \end{multicols}
                    \end{figure}

    A braid on $n$ strands determines a permutation on points $1,\dots,n$ giving a surjection $\pi:B_n \rightarrow S_n$, where $S_n$ is the symmetric group on a set of $n$ points. For a braid $b$, the permutation $\pi_b=\pi(b)$ sends the top position of each strand to its bottom position. We compose permutations from left to right like braid words, so $\pi_{ab}=\pi_a\pi_b$.
    
    The \textit{pure braid group} $PB_n$ on $n$ strands is the kernel of this surjection, that is, each strand begins and ends at the same position.

    \subsection{Braids via configuration spaces and mapping class groups}

    The braid group is also defined via configuration spaces. On the complex plane $\C$, the \textit{ordered configuration space} of $n$ points denoted $\text{Conf}_n(\C)$ is 
    \[
        \text{Conf}_n(\C)=\{(z_1,\dots,z_n)\in \C \times \dots \times \C \colon z_i \neq z_j~ \text{if}~i\neq j\}.
    \]
    The symmetric group acts freely on $\text{Conf}_n(\C)$ permuting the coordinates in each element $z=(z_1,\dots , z_n)$. The orbit space of the action given as $\text{UConf}_n(\C)=\text{Conf}_n(\C)/S_n$ is called the \textit{unordered configuration space} on $n$ points,
    \[
        \text{UConf}_n(\C)=\{\{z_1,\dots,z_n\}\subset \C \colon z_i \neq z_j~ \text{if}~i\neq j\}.
    \]
    The orbit space projection is $\tau:\text{Conf}_n(\C) \longrightarrow \text{UConf}_n(\C)$ and choosing the reference configuration as base point $p=(p_1,\dots,p_n)\in \text{Conf}_n(\C)$ gives another description of the pure braid group $PB_n$ and the braid group $B_n$ on $n$ strands to be the fundamental groups,
    \[
        PB_n=\pi_1(\text{Conf}_n(\C),p), \qquad B_n=\pi_1(\text{UConf}_n(\C),\tau(p)).
    \]
    Every loop in $\text{UConf}_n(\C)$ based at $\tau(p)$ lifts uniquely to a path in $\text{Conf}_n(\C)$ starting at $p$. The endpoint of this path is a permutation of the coordinates of $p$, so the path is a loop precisely when the corresponding braid is pure. Thus we obtain the short exact sequence 
    \[
        1 \longrightarrow PB_n \xlongrightarrow{\tau_*} B_n \xlongrightarrow{\pi} S_n \longrightarrow 1,
    \]
    where $\tau_*$ identifies the pure braid group with a subgroup of $B_n$ and $\pi$ assigns to each braid the permutation induced on its endpoints.

    Let $\text{Homeo}^+(D,P;\partial D)$ denote the group of orientation preserving homeomorphisms of $D$ preserving $P$ setwise and fixing $\partial D$ pointwise. The \textit{mapping class group} of the $n$-punctured disk is defined by
    \[
        \cM(D,P;\partial D)\coloneqq \pi_0(\text{Homeo}^+(D,P;\partial D)).
    \]
    A path of configurations starting at $P$ extends to an ambient isotopy $h_t$ of $D$, $0\leq t\leq 1$ starting at the identity and fixing $\partial D$ pointwise. For a loop $\gamma$, the endpoint $h_1$ represents the corresponding mapping class which depends only on the based homotopy class of $\gamma$, independently of the chosen extension. A geometric braid gives such a loop by following its strands from bottom to top. Since $\inter D$ is homeomorphic to $\C$, we obtain the identifications 
    \[
        B_n \cong \pi_1(\text{UConf}_n(\inter D),P) \cong \cM(D,P;\partial D). \tag{B}\label{eq:identifications}
    \]
    We multiply mapping classes by composition, $[f][g]=[f.g]$ and we multiply loops so that $\gamma \delta$ traverses $\delta$ first and then $\gamma$. With these conventions, the maps that send a geometric braid to its loop and to its mapping class $[h_1]$ are isomorphisms of groups. These conventions match the product of braids; since $b$ lies below in $ab$, the loop of $ab$ traverses the loop of $b$ first and the final map of its isotopy is $h_a \circ h_b$. Pure braids correspond to mapping classes fixing every point of $P$. Free homotopy classes of configuration loops with no fixed base point correspond to conjugacy classes in $B_n$.
    
\section{Periodic braided entanglements}\label{sec:periodicbraidedentanglements}
    To a physical braided entanglement in $3$-space that is periodic in one dimension, we associate a braid up to conjugacy. Thereafter, we restrict our study to equistrand entanglements, whose strands are images of one strand under isometries of $\Rbb^3$ and use a slab decomposition to connect the geometry of such structures to their braid words.

    \subsection{Definition and equivalence}\label{subsec:definitionandequivalence}

        \begin{definition}[Periodic piecewise-linear braided entanglement]\label{def:entanglement}
        In the standard cartesian coordinates in $\Rbb^3$, let $L$ be an oriented line and $l>0$. A \emph{periodic piecewise-linear braided entanglement} on $n$-strands with axis $L$ and period $l$, is a union 
        \[
        E=\bigcup_{i=1}^n C_i,
        \qquad 
        C_i = \{(f_i(t),t):t \in \Rbb\}
        \]
        where each 
        $f_i:\Rbb \longrightarrow \Rbb^2$ is continuous and piecewise linear with finitely many segments in a period. We require 
        \[
        f_i(t) \neq f_j(t) \qquad \text{for all } t \in \Rbb \text{ and } i\neq j,
        \]
        and 
        \[
        E+(0,0,l)=E, \text{ that is }\{f_i(t+l):1\leq i \leq n\}=\{f_i(t):1\leq i \leq n\}.
        \]
    \end{definition}

    From here on, an entanglement will mean a periodic piecewise-linear braided entanglement. The axis $L$ is not to be confused with the standard braid axis of a closed braid. The specified period $l$ does not need to be the least positive period and translation along $L$ may permute the strands.
    
    Two objects $(E_1,L_1,l)$ and $(E_2,L_2,l)$ are \emph{congruent} if there is a rigid motion $g(x)=Ax+b$, with $A\in SO(3)$ and $b\in \Rbb^3$, such that
    \[
        g(E_1)=E_2, \qquad g(L_1)=L_2, \qquad Au_1=u_2,
    \]
    where $u_i$ is the positive unit direction of $L_i$. The ambient orientation and the orientation of the entanglement axis are preserved. 
    After both oriented axes are identified with the positively oriented $z$-axis, an admissible motion is of the form
    \[
       g_{\theta,c}(v,z)=(R_\theta v,z+c),\qquad R_\theta\in SO(2),\quad c\in\Rbb.
    \]
    Every entanglement is congruent to one whose axis is the positively oriented $z$-axis. From now on, we assume this and denote points of $\Rbb^3$ as $(v,z)$, where $v\in \Rbb^2$.
    
\subsection{The braid of an entanglement}

    We take the disk $D$ of Section~\ref{sec:prelims} large enough that $E \subset \inter D\times \Rbb$. At a cut height $a$, let $P_a=\{f_1(a), \dots,f_n(a)\}$. Restricting the $f_i$ to $[a,a+l]$ gives 
    \[
        f_i:[a,a+l]\longrightarrow \inter D, \qquad f_i(a+l)=f_{\nu(i)}(a),
    \]
    where $\nu \in S_n$. The $n$ paths
    \[
        [0,l]\longrightarrow D\times[a,a+l], \qquad t\longmapsto(f_i(a+t),a+t)
    \]
    are disjoint. Thus, the periodic unit of $E$ is a geometric braid with endpoint configuration $P_a$. The endpoints $P_a$ of this geometric braid depend on the object and on the cut. To compare braids arising from different objects and cut heights, we transport them to the reference configuration $P$ of Section~\ref{sec:prelims}.
    
    \begin{definition}[Marking]
        A marking at $a$ is a homeomorphism 
        \[
            m: (D,P_a) \longrightarrow (D,P)
        \]
        satisfying
        \[
            m \big|_{\partial D}= \id, \qquad m(P_a)=P.
        \]      
    \end{definition}

    Write $\gamma_E(z)=\{f_1(z),\dots,f_n(z)\}$ for the configuration at height $z$. Since $E$ has period $l$, the configurations $\gamma_E(a+t),~0\leq t\leq l,$ form a loop of configurations in $\inter D$ based at $P_a$. By Section~\ref{sec:prelims}, this motion of points extends to an isotopy $h_t$ of $D$, $0\leq t \leq l$, that starts at the identity, fixes $\partial D$ pointwise and satisfies $h_t(f_i(a))=f_i(a+t)$ for all $i$ and $t$. Its final map $h_l$ preserves $P_a$, so $m\circ h_l \circ \inv{m}$ fixes $\partial D$ pointwise and preserves $P$. We set
    \[
        \beta_E^{(a,m)}=[m\circ h_l \circ \inv{m}]\in \cM(D,P;\partial D)\cong B_n.
    \]
    
    We show that this braid determines a conjugacy class which is preserved by admissible motions between congruent objects. 
    \begin{proposition}\label{prop:braidofanobject}
        Let $E$ be an entanglement with a period $l>0$. Then the following are true
        \begin{enumerate}
            \item The braid $\beta_E^{(a,m)}$ does not depend on the choice of the isotopy $h_t$.
            \item $\beta_E^{(a,m)}$ is independent of the cut height and marking up to conjugacy.
            \item the braid representatives of congruent entanglements are conjugate in $B_n$.
        \end{enumerate}
    \end{proposition}
    \begin{proof}
        \begin{enumerate}
            \item If $h'_t$ is another such isotopy, then $h_t^{-1}\circ h'_t$ fixes every point of $P_a$ and of $\partial D$. It starts at the identity since $h'_t(f_i(a))=f_i(a+t)=h_t(f_i(a))$. Thus $h_l$ and $h_l'$ are isotopic relative to $P_a \cup \partial D$. Therefore, they give the same mapping class in $\cM(D,P;\partial D)$ and $m\circ h_l \circ \inv{m}$ and $m\circ h'_l \circ \inv{m}$ give the same braid.
            \item For two markings $m_0,m_1$ at $a$, the homeomorphism $c=m_1m_0^{-1}$ fixes $\partial D$ pointwise and preserves $P$ setwise. Since $m_1h_lm_1^{-1}=c(m_0h_lm_0^{-1})\inv{c}$, we get
            \[
                \beta_E^{(a,m_1)}=[c]\beta_E^{(a,m_0)}[c]^{-1}.
            \]
            By periodicity, it suffices to compare $a$ with $a'$ satisfying $a<a'<a+l$. Let $\alpha$ be the configuration path from height $a$ to $a'$ and $\omega$ the path from $a'$ to $a+l$. The loop for the cut $a$ follows $\alpha$ and then $\omega$; by periodicity, the loop for $a'$ follows $\omega$ and then $\alpha$. Let $r,s$ be the final maps of isotopies extending these two paths, as above. Performing the isotopy for $\alpha$ and then for $\omega$, composed with $r$ gives an isotopy for the cut $a$ with final map $sr$. In the same way, the cut $a'$ has an isotopy with final map $rs$. By part~(1), we may use these isotopies. At $a'$, use the marking $m'=m\inv{r}$. Then we get
            \[
                \beta_E^{(a',m')}=[m\inv{r}(rs)r\inv{m}]=[m(sr)\inv{m}]=\beta_E^{(a,m)}.
            \]
            \item By definition, a congruence is a rotation $\rho_{\theta}(v,z)=(R_{\theta}v,z)$ about the axis followed by a translation along it so it suffices to consider these two cases. Let $E_1=\rho_{\theta}(E_1)$. Extend $R_{\theta}$ on a concentric disk containing all strand positions to a homeomorphism $\sigma_{\theta}$ of $D$ that fixes $\partial D$, by decreasing the rotation angle to zero in the surrounding annulus. If $h_t^1$ extends the point motion of $E_1$, then $h_t^2=\sigma_{\theta}h^1_t\sigma_{\theta}^{-1}$ extends that of $E_2$. Also, $m_2=m_1\sigma_{\theta}^{-1}$ is a marking for $E_2$ at $a$. Hence
            \[
                \beta_{E_2}^{(a,m_2)}=[m_2h_l^2m_2^{-1}]=[m_1h^1_lm_1^{-1}]=\beta_{E_1}^{(a,m_1)}.
            \]
            For a translation $E_2=E_1+(0,0,c)$, we have $\gamma_{E_2}(t)=\gamma_{E_1}(t-c)$. Thus the unit of $E_2$ over $[a,a+l]$ gives the same loop as the unit of $E_1$ over $[a-c,a-c+l]$ and $\beta_{E_2}^{(a,m)}=\beta_{E_1}^{(a-c,m)}$. In both cases the result follows from part~(2).
        \end{enumerate}
    \end{proof}
    
    We write $\beta_E$ for a representative for this conjugacy class when the cut or marking does not need to be specified.

\subsection{Equistrand entanglements}

    We now restrict to entanglements whose strands are rigidly identical. Assume $n\geq 2$. We orient the strands along the direction of increasing $z$-coordinate and read braid diagrams from top to bottom in the direction of decreasing $z$ and braid words in $B_n$ from left to right.
    For $a\in \Rbb$, let $T_a:\Rbb^3\rightarrow\Rbb^3$, with $T_a(x,y,z)=(x,y,z+a)$, denote the translation by $a$ along the longitudinal axis $L$. 
    
    \begin{definition}[Equistrand entanglement]\label{def:equistrandentanglement}
        A periodic piecewise linear braided entanglement $(E,l)$ is called an equistrand entanglement if there exists a periodic strand $C$ with minimum period $l>0$  and isometries
        \begin{equation}
         g_i(v,z)=(Q_iv+b_i, \varepsilon_i z+c_i), \quad Q_i\in O(2),\quad \varepsilon_i\in \{\pm 1\}, \quad b_i \in \Rbb^2, \quad c_i\in \Rbb. 
        \end{equation}
        such that
        \[
            C_i=g_i(C), \qquad 1\leq i \leq n.
        \]
         
    \end{definition}
    If $C=\{(f(t),t):t\in \Rbb\}$, then $f_i(z)=Q_if\big(\varepsilon_i(z-c_i)\big)+b_i$.
    
    Let $l>0$ be the least common individual period of the strands. Then, $T_a(v,z)=(v,z+a)$. Since the longitudinal direction of the strands is preserved up to reversal, it follows that
    \begin{equation}\label{eq:periodicstrands}
         \{a\in \Rbb: T_a(C_i)=C_i, \text{ for each }i\}=l\Z. 
    \end{equation}
    In particular, $T_l(E)=E$, but $l$ need not be the minimum setwise period of $E$.

    Note that the maps $g_i$ need not preserve the object $E$ as a whole. If the symmetries of the entanglement satisfying $g(E)=E$, act transitively on the strands, then $E$ is an equistrand entanglement. The converse need not be true. We exclude straight strands because they have no minimum positive period.

     \subsection{Slab decompositions}

     Let $E$ be an equistrand entanglement with individual period $l>0$. Fix a vertical projection up to rotation about $L$ such that the crossings over one period are transverse double points. Such a motion changes $\beta_E$ only by conjugation. The heights at which they occur may be perturbed infinitesimally so that they occur at distinct heights. Choose a cut height $a$ containing no projected crossing, then we have
     \[
        E[a,a+l] = E \cap (D \times [a,a+l]) = \bigcup_{i=1}^n\{(f_i(z),z):a\leq z \leq a+l\}.
     \]
     $E[a,a+l]$ is a geometric braid on $n$ strands representing a unit of $E$.
     \begin{corollary}
         Since $f_i(a+l)=f_i(a)$, for $1\leq i\leq n$, therefore its marked representative is pure, $\beta_E \in PB_n$.
     \end{corollary}
      

     \begin{definition}[Slab decomposition]\label{def:slabdecomposition}
         Let $E$ be an equistrand entanglement with individual period $l>0$. We say that $E$ admits a slab decomposition with respect to a vertical projection up to rotation if for an integer $q\geq 1$, there exist a sequence of heights
     \[
        a=a_0<a_1< \dots <a_q =a+l,
     \]
      none of which is the height of a crossing. The \textit{$k$th slab} is the geometric $n$-braid 
      \[
        E_k=E \cap (D \times [a_k,a_{k+1}]), \qquad 0\leq k <q,
      \]
      and the slabs $E_0, \dots E_{q-1}$ form a \textit{slab decomposition} of the unit $E[a,a+l]$.
     \end{definition}
     The points $(f_i(a_k),a_k$ project to $n$ distinct positions at height $a_k$. Order these from left to right. Let $c_k \in S_n$ send the endpoint of a strand at the top of the slab $E_k$ to its endpoint at the bottom of the slab. Let $N_k$ be the number of crossings in slab $E_k$ and $w_k$ be the braid word of the projection of $E_k$. The braid representative of $E$ can then be written as the product of the braids of the slabs, 
     \[
        \beta_E=w_{q-1}\dots w_1w_0, \qquad \pi(\beta_E)=c_{q-1}\dots c_1c_0.
     \]

     \begin{lemma}\label{lem:minlay}
        Suppose the permutation $c_k$ of a slab $E_k$ is an $n$-cycle, then $E_k$ contains at least $n-1$ crossings. If $N_k=n-1$, then $w_k$ consists of each Artin generator $\sigma_i$ exactly once. Suppose the endpoint permutations are equal $n$-cycles $c_i=c_j$, for two slabs with $n-1$ crossings, then their words can be put in the same generator order by commuting non-adjacent generators.
     \end{lemma}

     \begin{proof}
         Suppose the generator $\sigma_i^{\pm 1}$ does not occur in $w_k$. Then the endpoint permutation $c_k$ preserves the set $\{1,\dots ,i\}$. But $c_k$ is an $n$-cycle and it permutes each position, so every generator index $1,\dots n-1$ must occur in $w_k$.
         Suppose $w_i,w_j$ have $n-1$ crossings and equal endpoint permutations $c_i=c_j$. We use the far commutativity relation and induction to show that $w_i,w_j$ can be rearranged to have the same order of generators. For $n=2$, it is trivial. Let $n \geq 3$ and $s_k \in \{\pm 1\}$. If the generator $\sigsi{n-2}$ occurs before $\sigsi{n-1}$ in the word $w_j$, then $\sigsi{n-1}$ can be moved to the right end by far commutativity and to the left end otherwise. Thus
         \[
            w_i=\sigsi{n-1}u \quad \text{or} \quad w_i=u\sigsi{n-1},
         \]
         and
         \[
            c_i(n)=\pi_{\sigsi{n-1}u}(n)\leq n-2 \quad \text{or} \quad c_i(n)=\pi_{u\sigsi{n-1}}(n)=n-1.
         \]
         Without loss of generality, suppose $\sigsi{n-1}$ can be moved to the left end in the word $w_i$.
         Since the endpoint permutations of $w_i, w_j$ are equal, $\sigsi{n-1}$ is forced to commute to the left in $w_j$, that is $w_j=\sigsi{n-1}u'$. Then
         \[
            (n-1 \ n)\pi_u= (n-1 \ n)\pi_u'.
         \]
         Thus $u,u'$ are braid words on $n-1$ strands, each with $n-2$ crossings and equal endpoint permutations. By induction hypothesis, we are done.      
     \end{proof}

     \begin{lemma}\label{lem:minimalcrossingundertransitivity}
         Let $E$ be an equistrand entanglement on $n\geq 2$ strands with individual period $l>0$ and let $h>0$ be the least setwise period of $E$. If the translation $T_h$ cyclically permutes the strands, then $l=nh$ and every vertical projection of a unit $E[a,a+l]$ has at least $n(n-1)$ crossings.
     \end{lemma}

     \begin{proof}
         Observe that the translations that preserve $E$ are of type $T_{kh}$, $k\in \Z$. Also, $t_{kh}(C_i)=C_{i+k}$ fixes every strand exactly when $n$ divides $k$. By equation~\ref{eq:periodicstrands}, $l$ is the least positive such translation length, so $l=nh$. Now, fix a vertical projection and choose cut-height $a$ such that no crossing lies at the heights $a+kh$, for $k\in \Z$. Cut the unit into the $n$ slabs $E\cap (D \times [a+kh,a+(k+1)h])$ for $0\leq k <n$. Since $T_h(C_i)=C_{i+1}$, we have that $f_{i+1}(z+h)=f_i(z)$. Thus, the strand meeting the lower end of a slab at $f_{i+1}(a+kh)$ meets its upper end at $f_{i+1}(a+kh+h)=f_i(a+kh)$. Hence the endpoint permutation of every slab is an $n$-cycle. By Lemma~\ref{lem:minlay}, each of the $n$ slabs has at least $n-1$ crossings, therefore the unit has at least $n(n-1)$. 
     \end{proof}

     \section{Diagonal and special diagonal braids} 
     In this section, we characterise the braids by their word type, that are obtained using slab decompositions and discuss the symmetries of equistrand entanglements that induce these word types on their braid representatives.
     
     \begin{definition}[Diagonal Factor]
         For $n>0$, a diagonal factor $F$ in the braid group $B_n$ is a word of type $F=\sigsi{1}\dots \sigsi{n-1}$, with $s_j \in \{\pm 1\}$.
     \end{definition}

     \begin{lemma}\label{lem:ordlay}
         Let $(i_1, \dots , i_{n-1})$ be an ordering of $\{1,\dots ,n-1\}$. For $q \geq 1$, the braid word 
         \[
            W=\prod_{k=1}^q(\sigma_{i_1}^{s_{k,i_1}}\dots \sigma_{i_{n-1}}^{s_{k,i_{n-1}}}), \quad s_{k,j}\in\{\pm 1\},
         \]
         is conjugate to a product of $q$ diagonal factors. If $q=1$, the sign of each generator is preserved.
    \end{lemma}
         
    \begin{proof}
         In the product $W$, identify the position of $\sigma_1^{\pm1}$ in the first factor, say $1=i_M$, for some $1\leq M \leq n-1$. Since each factor in the product $W$ has the same ordering of the generator indices and each generator occurs exactly once,
         \[
            \sigma_{i_M}^{s_{k,i_M}}=\sigma_1^{\pm 1}, \qquad \text{for all }1\leq k\leq q.
         \]
         Thus,
         \[
            W=\prod_{k=1}^q (\sigma_{i_1}^{s_{k,i_1}}\dots \sigma_{i_{M-1}}^{s_{k,i_{M-1}}}\sigma_1^{\pm 1}\sigma_{i_{M+1}}^{s_{k,i_{M+1}}} \dots \sigma_{i_{n-1}}^{s_{k,i_{n-1}}}), \quad s_{k,j}\in\{\pm 1\}.
         \]
         Conjugate $W$ with the word on the left of $\sigma_1^{\pm 1}$ to bring it to the first position, then regroup terms so that $\sigma_1^{\pm 1}$ is the first term in each factor and each factor has $n-1$ terms. This is a cyclic shift, 
         \begin{align*}
             W_1 &= (\sigma_1^{\pm 1}\sigma_{i_{M+1}}^{s_{1,i_{M+1}}} \dots \sigma_{i_{n-1}}^{s_{1,i_{n-1}}})\dots (\sigma_{i_1}^{s_{q,i_1}}\dots \sigma_{i_{M-1}}^{s_{q,i_{M-1}}}\sigma_1^{\pm 1}\sigma_{i_{M+1}}^{s_{q,i_{M+1}}} \dots \sigma_{i_{n-1}}^{s_{q,i_{n-1}}})(\sigma_{i_1}^{s_{1,i_1}}\dots \sigma_{i_{M-1}}^{s_{1,i_{M-1}}})\\
             &= (\sigma_1^{\pm 1}\sigma_{i_{M+1}}^{s_{1,i_{M+1}}} \dots \sigma_{i_{n-1}}^{s_{1,i_{n-1}}}\sigma_{i_1}^{s_{2,i_1}}\dots \sigma_{i_{M-1}}^{s_{2,i_{M-1}}}) \dots (\sigma_1^{\pm 1}\sigma_{i_{M+1}}^{s_{q,i_{M+1}}} \dots \sigma_{i_{n-1}}^{s_{q,i_{n-1}}}\sigma_{i_1}^{s_{1,i_1}}\dots \sigma_{i_{M-1}}^{s_{1,i_{M-1}}})
         \end{align*}
         Now, identify the position of $\sigma_2^{\pm 1}$ in the first factor. Using Artin far commutativity, shift $\sigma_1^{\pm 1}$ to the right in the factor until it is the term preceding $\sigma_2^{\pm 1}$. By conjugation, shift the terms preceding $\sigma_1^{\pm 1}\sigma_2^{\pm 1}$ in the first product, to the right of $W_1$. This gives a word $W_2$ conjugate to $W$ where each factor is of type $(\sigma_1^{\pm 1}\sigma_2^{\pm 1}\dots \sigma_{i_{K}}^{s_{1,i_{K}}} )$ and has $n-1$ generators.
         
         After finitely many iterations we get a word $W_N$ conjugate to $W$, where each factor in $W_N$ is a diagonal factor. Since $W_N$ is obtained by cyclic shifts of the generators, the power of a generator within a given factor in $W$ is not preserved in general.

         If $q=1$, then conjugation permutes generators within one factor and therefore the power of each generator is preserved.
     \end{proof}
    
    \begin{definition}[Diagonal Braid]
        A braid $b \in B_n$, is called diagonal if
        \[
            b=F_1 \dots F_n, 
        \]
         where each $F_k$ is a diagonal factor.
    \end{definition}

    \begin{definition}[Special Diagonal Braid]
        A braid $b \in B_n$ is called special diagonal if $b=F^n$ for some diagonal factor $F = \sigma_1^{s_1} \hdots \sigma_{n-1}^{s_{n-1}}$. For a sign seuquence $s=(s_1, \dots, s_{n-1})\in \{\pm 1\}^{n-1}$, we write $F_s=\sigma_1^{s_1} \hdots \sigma_{n-1}^{s_{n-1}}$ and $b_s = F_s^n$.
    \end{definition}

    \begin{definition}[Uniform equistrand entanglement]\label{def:uniformity}
        An equistrand entanglement $E$ on $n$ strands called uniform if there exists a vertical projection up to rotation along $L$ and a slab decomposition of a unit $E[a,a+l]$ such that,
     \[
        c_0=\dots=c_{q-1}=c, \quad c \text{ is an $n$-cycle}, \text{ and}\quad N:=\sum_{k=0}^{q-1}N_k=n(n-1).
     \]
    \end{definition}
    
    Note that the restrictions imposed above are geometrical, and not a minimum over any equivalences in the braid group. 

     \begin{theorem}[Uniform equistrand entanglements admit diagonal representatives]\label{thm:unidiag}
         Let $E$ be a uniform equistrand entanglement with $q\geq1$, then there exists a sign sequence $s=(s_{i,j})\in \{\pm1\}^{n\times (n-1)}$ such that 
         \[
            \beta_E \sim \prod_{i=1}^n(\sigma_1^{s_{i,1}}\dots \sigma_{n-1}^{s_{i,n-1}}).
         \]
         
     \end{theorem}

     \begin{proof}
         It follows from Lemma~\ref{lem:minlay} that $N_k \geq n-1$. Hence,
         \[
            q(n-1)\leq \sum_{k=0}^{q-1}N_k=n(n-1),
         \]
         and so $q\leq n$. Since $\beta_E$ is pure and $E$ admits a slab decomposition with equal endpoint permutation across each slab, it follows that
         \[
            \id=\pi_{\beta_E}=c_{q-1}\dots c_0=c^q.
         \]
         Since $c$ is an $n$-cycle, it has order $n$ and $n \ |\ q$. Since $q\leq n$, so $q=n$. It also follows that $N_k=n-1$. By Lemma~\ref{lem:minlay}, each slab word $w_k$ contains each Artin generator exactly once and the slab words can be put in the same generator order. Now we can use Lemma~\ref{lem:ordlay} to conclude that there exists $b\in B_n$ and a sign sequence $s_{i,j}$ such that
         \[
            \inv{b}\beta_E b=\prod_{k=1}^{n}(\sigma_1^{s_{k,1}}\dots \sigma_{n-1}^{s_{k,n-1}}).
         \]
         Therefore, $\beta_E$ is conjugate to a diagonal braid.
     \end{proof}

     \subsection{Translational symmetry}

     Theorem~\ref{thm:unidiag} gives $n$ diagonal factors, which may differ across slabs. A translation along axis $L$ that permutes the strands cyclically, carries each slab onto the next making the factors equal.

     \begin{theorem}[Equistrand entanglements with translated strands are special diagonal]\label{thm:SDBcharacterisation}
        Let $E$ be an equistrand entanglement on $n\geq 2$ strands with individual minimum period  $l>0$. If at least one of the following conditions is true:
        \begin{enumerate}
            \item The translation $T_h$ cyclically permutes the strands, where $h>0$ is the least positive setwise period of $E$
            \[
                T_h(C_i)=C_{i+1}, \quad (1\leq i < n), \qquad T_h{C_n}=C_1,
            \]
            and some vertical projection of a unit $E[a,a+l]$ has exactly $n(n-1)$ crossings.
            \item $E$ is uniform and all $n(n-1)$ crossings in the uniform projection have the same sign.        
        \end{enumerate}
        Then $\beta_E$ is conjugate to a special diagonal braid. If $(1)$ is true then $l=nh$ and $E$ is uniform. If $(2)$ is true then $\beta_E$ is the full twist $\Delta^{\pm2}_n$.      
     \end{theorem}

     \begin{proof}
        \begin{enumerate}
            \item  Since $T_l(E)=E$ and $h$ is the minimum setwise period, $l=mh$ for some $m\in \Z_{>0}$. Since $T_{kh}(C_i)=C_{i+k}$, it follows that $T_{kh}$ fixes every strand individually exactly when $n\ |\ k$. In particular $n\ |\ m$. Since $T_{nh}$ fixes every strand, so $l\leq nh$. It follows that $m=n$, so $l=nh$. Choose $a$ such that no crossing of the given projection lies at the heights $a+kh$ and cut the unit $E[a,a+l]$ at these heights. Since $T_h(E)=E$, the slabs 
         \[
            E \cap (D \times [a+kh,a+(k+1)h]), \quad 0\leq k <n
         \]
         are translated copies of each other, that is, the translation $T_h$ maps each slab together with its projection, onto the next one; every slab starts with the same order (left to right) of the strands and all slabs have the same crossings in the same positions with the same signs. Let $w\in B_n$ be their common braid word, then $\beta_E=w^n$.

         Now, put $p_i=f_i(a)$. Since $T_h(C_i)=C_{i+1}$, we get
         \[
            f_{i+1}(a+h)=f_i(a)=p_i.
         \]
         Reading the diagram from top to bottom, the strand $C_{i+1}$ connects point $p_i$ at the upper cut to $p_{i+1}$ at the lower cut. Hence, the endpoint permutation cyclically permutes the $n$ points. Let $M$ be the number of crossings in one slab of height $h$. The $n$ translated slabs give $nM=n(n-1)$ crossings, so $M=n-1$. By Lemma~\ref{lem:minlay}, $w$ contains each Artin generator exactly once. Since all slabs have the same endpoint permutation ($n$-cycle), they form a slab decomposition so $E$ is uniform. Applying Lemma~\ref{lem:ordlay} with $q=1$, there exists $b\in B_n$ and signs $s_1,\dots s_{n-1}\in \{\pm1\}$ such that 
         \[
            \inv{b}wb=\sigsi{1}\dots \sigsi{n-1}.
         \]
         Therefore,
         \[
            \inv{b}\beta_Eb = \inv{b}w^n b = (\inv{b}w b)^n = (\sigsi{1} \dots \sigsi{n-1})^n.
         \]

         \item Suppose every crossing has sign $s\in \{\pm 1\}$. Using lemmas~\ref{lem:minlay},\ref{lem:ordlay} and theorem~\ref{thm:unidiag}, the representative $\beta_E$ can be written up to conjugacy as a product of $n$ diagonal factors. Since every crossing has sign $s$, so every resulting factor is $F=\sigma_1^s \dots \sigma_{n-1}^s$. Hence $\beta_E$ is conjugate to $F^n=\Delta^{2s}_n$ because $(\sigma_1 \dots \sigma_{n-1})^n=(\sigma_{n-1}\dots \sigma_1)^n=\Delta^{2}_n$ is the full twist. Since the full twist generates the center $Z(B_n)$, its conjugacy class is $[\Delta^{2s}_n]$ and so $\beta_E=\Delta^{2s}_n$.
         \end{enumerate}
     \end{proof}
     
     \begin{remark}
         By Lemma~\ref{lem:minimalcrossingundertransitivity}, the projection in part~(1) of Theorem~\ref{thm:SDBcharacterisation} has the minimum number of crossings. In particular, Theorem~\ref{thm:SDBcharacterisation}~part(1) holds for every uniform equistrand entanglement whose least positive setwise period cyclically permutes its strands. Moreover, it has a converse: every special diagonal braid is realised by such an object with an explicit realisation given by vertical translates of a single strand whose view from the top is a chain of diamonds. Each diamond corresponds to a block of equal signs in the powers in the word of the special diagonal factor $F$.
     \end{remark}

     \begin{theorem}\label{thm:diamondparametrisationofSDBs}
        Let $n\geq 2$, $(s_1,\dots,s_{n-1})\in \{\pm1\}^{n-1}$ be a sign sequence and $h>0$. The entanglement $E$ constructed below is an equistrand entanglement on $n$ strands with the following properties.
        \begin{enumerate}
            \item The strands of $E$ are vertical translates of one piecewise linear strand and they are pairwise disjoint.
            \item The individual period of strands is $l=nh$, the least positive setwise period of $E$ is $h$ and $T_h$ cyclically permutes the strands.
            \item Its projection to the $xz$-plane has exactly $n(n-1)$ crossings per period, that is, $E$ is uniform.
            \item $\beta_E=(\sigsi{1}\dots \sigsi{n-1})^n$.
        \end{enumerate}
     \end{theorem}

         

     \begin{proof}
         Suppose $n\geq 2$, $l>0$ and $b= F^n $ with $F=\sigsi{1} \dots \sigsi{n-1} $ be a special diagonal braid on $n$ strands. Let $l=nh$. We construct a piecewise linear strand whose projection on the $xy$-plane is a chain of diamonds. We obtain the remaining strands by translating it along the $z$-axis.
         Let 
         \[
            r=1+ \#\{j:1\leq j \leq n-2, s_j\neq s_{j+1}\}.
         \]
         Order the positions of the sign changes in the word, together with two endpoints, as
         \[
            0=j_0<j_1<\dots <j_r=n-1.
         \]
         Thus, for each $1\leq k \leq r$, we have $s_{j_{k-1}+1}=\dots=s_{j_k}=e_k$. Define 
         \[
            a_k=-2+\frac{4j_k}{n-1}, \qquad 0\leq k \leq r,
         \]
         and the continuous piecewise linear function as
         \[
            p(x)=e_k \min\{x-a_{k-1}, a_k-x\}, \qquad a_{k-1}\leq x \leq a_k.
         \]
         Then $y=\pm p(x)$ form a diamond on this interval with vertices
         \[
            (a_{k-1},0), \qquad (\frac{a_{k-1}+a_k}{2},\pm\frac{a_{k}-a_{k-1}}{2}), \qquad (a_k,0).
         \]
         Consecutive diamonds intersect at their vertices on the $x$-axis. In particular $p(-2)=p(2)=0$. Now we define continuous functions $X,Y: [0,n]\rightarrow \Rbb$ as follows
         \[
            X(u) = \begin{cases}
                                2-4u, & 0\leq u \leq 1, \\
                                -2+\frac{4(u-1)}{n-1}, & 1\leq u \leq n, \\
                                
                            \end{cases}
                            \qquad
                            Y(u)= \begin{cases}
                                p(X(u)), & 0\leq u \leq 1,\\
                                -p(X(u)), & 1\leq u \leq n,\\
                            \end{cases}
         \]
         We can extend them to $\Rbb$ to be $n$-periodic by requiring $X(u+n)=X(u)$ and $Y(u+n)=Y(u)$. The extensions are piecewise linear and continuous. Now, for $i\in \{0,\dots , n-1\}$, put
         \[
            \gamma_i(t)=\left(X\left(\frac{t}{h}+i\right),Y\left( \frac{t}{h}+i\right),t \right), \qquad t\in \Rbb.
         \]
         Let $C_i=\gamma_i(\Rbb)$, and $E=\bigcup_{i=0}^{n-1}C_i$. Since $\left| X \right|, \left| Y \right|\leq 2$, we can choose a disk such that the curves $C_i$ lie in its interior throughout the sweep of $D\times \Rbb$ of the periodic unit. The indices of the strands are taken modulo $n$.

         Since the curve $C_0=\{(X(u),Y(u), hu):u\in \Rbb\}$ satisfies $C_i=C_0+(0,0,-ih)$, thus the strands are related by translations and are rigidly identical. We now show that they are pairwise non-intersecting.
         
         Let $x_i(t)=X(\frac{t}{h}+i)$ and $y_i(t)=Y(\frac{t}{h}+i)$. Since the strands are parametrised by height $t$, an intersection of strands $i,j$ means $(x_i(t),y_i(t),t)=(x_j(t),y_j(t),t)$. We find the coordinates for all possible crossings in the $xz$-plane projection and show that for those positions, the $y$-coordinates are not equal. Consider a slab 
         \[
            kh\leq t \leq (k+1)h, \qquad t=(k+s)h, \qquad 0\leq s \leq 1.
         \]
         Choose $i \equiv -k \pmod{n}$. For $1\leq j <n$, we have
         \[
            x_i(h(k+s))=2-4s, \qquad x_{i+j}(h(k+s))=-2 + \frac{4(j+s-1)}{n-1}.
         \]
         If $j\neq j'$, and $j,j' \in \{1, \dots, n-1\}$, 
         \[
            x_{i+j}(h(k+s))-x_{i+j'}(h(k+s))=\frac{4(j-j')}{n-1}\neq 0.
         \]
        Therefore, in the projection of this slab on the $xz$-plane, each crossing involves the strand $C_i$. For $1\leq j <n$,
        \[
            x_{i}(h(k+s))-x_{i+j}(h(k+s))=\frac{4(n-j-ns)}{n-1}.
        \]
        Thus, the strands $i$ and $i+j$ have equal $x$-coordinates exactly at the height
        \[
            t_{k,j}=h\left( k+\frac{n-j}{n} \right).
        \]
        and
        \[
            x_i(t_{k,j})=x_{i+j}(t_{k,j})=\frac{4j}{n}-2, \quad y_i(t_{k,j})=p\left(\frac{4j}{n}-2\right), \quad y_{i+j}(t_{k,j})=-p\left(\frac{4j}{n}-2\right).
        \]
        We have $y_i(t_{k,j})-y_{i+j}(t_{k,j})=2p\left(\frac{4j}{n}-2\right)$. Since $j<n$, 
        \[
            j-1 < \frac{(n-1)j}{n}<j,
        \]
        the strands lie strictly between the $x$-axis vertices of the corresponding diamond, that is, the point $\frac{4j}{n}-2$ lies strictly between the following points,
        \[
            -2+\frac{4(j-1)}{n-1}<\frac{4j}{n}-2<-2+\frac{4j}{n-1}.
        \]
        The zeroes of $p$ are the points $a_k$. By definition of $p$, we get
        \[
            p\left(\frac{4j}{n}-2\right) \neq 0.
        \]
        and its sign is that of the block containing $j$, namely $s_j$ Therefore,
        \[
            y_i(t_{k,j})-y_{i+j}(t_{k,j})=2p\left(\frac{4j}{n}-2\right)\neq 0.
        \]
        Hence the strands are pairwise non-intersecting.

        By periodicity of $X(u), Y(u)$ we have that $T_h(C_i)=C_{i-1 \pmod{n}}$, and $T_l(C_i)=C_i$. Thus $T_h$ preserves the entire physical object $E$ and cyclically permutes its strands in the order $C_i \mapsto C_{i-1}$. Also, observe that since the function $X(u)$ attains the value $2$ exactly at $n\Z$, therefore $C_i \cap \{x=2\}=\{(2,0,ml-ih):m\in \Z\}$. If a translation $T_d$ satisfies $T_d(C_i)=C_i$, then it must preserve the set $C_i \cap \{x=2\}=\{(2,0,ml-ih):m\in \Z\}$. Hence $d\in l\Z$. Since $T_l(C_i)=C_i$, the least positive individual period of the strands is $l=nh$.

        Similarly, we have that $E\cap \{x=2\}=\{(2,0,mh): m\in \Z\}$. Therefore, any setwise period of $E$ under translation along the axis $L$, must lie in $h\Z$. Since $T_h(E)=E$, it follows that the minimum positive setwise period of $E$ is $h$.

        Finally, we show that the braid representative $\beta_E$ of the equistrand entanglement $E$ is exactly a special diagonal braid, that is $\beta_E=F^n$ for some diagonal factor $F$. As shown before, the strands $C_i$ and $C_{i+j}$ have a crossing at height $t_{k,j}$, in the $k$th slab. The other crossing of $C_i, C_{i+j}$ occurs in slab $k'=(k-j)\mod{n}$. At height $t_{k,j}$, exactly $j-1$ other strands lie to left of the crossing. Thus, the index of the corresponding generator is $j$. The sign of the power $s_j$ is obtained by the relative position of the $y$-coordinate at that height in the following way. Since $t_{k,n-1}<\dots <t_{k,1}$, reading the slab from top to bottom (in the direction of decreasing $z$), gives $F=\sigsi{1}\dots \sigsi{n-1}$. There are $n$ slabs over the $z$-interval $[0,l]$. Thus, the diagram has $n(n-1)$ crossings and the braid representative is given by $\beta_E=F^n \in B_n$.
        
     \end{proof}

     Theorems~\ref{thm:SDBcharacterisation} and~\ref{thm:diamondparametrisationofSDBs} combine to give a characterisation of special diagonal braids among the braids of equistrand entanglements that can be simply stated as follows.

     \begin{corollary}\label{cor:sdbsimpleequivalence}
         For $n\geq 2$ and a braid $b\in B_n$ on $n$-strands, the following are equivalent.
         \begin{enumerate}
             \item $b$ is conjugate to a special diagonal braid
             \item $b$ is conjugate to $\beta_E$ for a uniform equistrand entanglement $E$ whose least setwise period cyclically permutes its strands.
             \item $b$ is conjugate to $\beta_E$ for an equistrand entangelment $E$ whose least positive setwise period cyclically permutes its strands and has a vertical projection with exactly $n(n-1)$ crossings per period.
         \end{enumerate}
     \end{corollary}

     \begin{proof}
         The proof of $(1)$ implies $(2)$ is given by Theorem~\ref{thm:diamondparametrisationofSDBs}. $(2)$ implies $(3)$ because a uniform projection has $n(n-1)$ crossings and $(3)$ implies $(1)$ by Theorem~\ref{thm:SDBcharacterisation}.
     \end{proof}





\subsection{Half-turn symmetry}
    In $\Rbb^3$, a half-turn about a horizontal axis turns an object upside down. It reverses the order in which the strands cross. This gives a relation of $\beta_E$ to the word obtained by writing it in reverse as follows.
    
    \begin{theorem}
        Suppose $E$ is an equisrand entanglement with axis $L$ that is invariant under a half-turn about some horizontal axis perpendicular to $L$. Then $\beta_E=w_1\dots w_m$ is conjugate to $\text{rev}(\beta_E)=w_m \dots w_1$ where $w_i=\sigma_k^{s_k}$, $s_k\in \{\pm1\}$.
    \end{theorem}

    \begin{proof}
         By Proposition~\ref{prop:braidofanobject} part (3), we can rotate $E$ about $L$ and translate it along $L$ so that this line is the $x$-axis, that is, $r(E)=E$ for $r(x,y,z)=(x,-y,-z)$. Let $E$ be an equistrand entanglement. Let $\beta_E^{(a.m)}=\sigma_{i_1}^{s_1}\dots \sigma_{i_N}^{s_N}$ be a braid representative of the unit $E[a,a+l]$, read from top to bottom. The half turn $r(x,y,z)=(x,-y,-z)$ sends the geometric braid unit $E[a,a+l]$ to $E[-a-l,-a]$. Thus, the half turn leaves the $x$-coordinate unchanged while reversing the height and depth. As a consequence, the order of crossings is reversed and the indices and powers of the generators are preserved. Therefore the representative of the rotated unit, has the word $\beta_{r(E)}=\sigma_{i_N}^{s_N}\dots \sigma_{i_1}^{s_1}$. Both words represent two units of the same physical object $E$, therefore their representatives are conjugate. Hence $\beta_E $ is conjugate to $\text{rev}(\beta_E)$.
    \end{proof}

   \begin{corollary}
       If a uniform equistrand entanglement $E$ admits a half turn symmetry, its diagonal braid representative is conjugate to the word written in reverse.
   \end{corollary}

\section{Linking of strands}

    \subsection{Subbraids and linking numbers}
        
        \begin{definition}[$k$-subbraid]
            Let $b\in B_n$ be a braid on $n$~strands and let $S\subset \{1,\dots,n\}$ with $\#(S)=k$. A $k$-subbraid denoted $b_S\in B_k$, is the braid obtained by deleting $n-k$ strands of $b$ that are not in $S$ and relabelling the remaining endpoints as $1,\dots ,k$ from left to right. We denote by $S_b^k$ the set of all $k$-subbraids of the braid $b$. For distinct strands $i$ and $j$, the $2$-subbraid $b_{\{i,j\}}$ is called the \textbf{$ij$-subbraid}, or the subbraid formed by $i$ and $j$. We write $b\setminus i$ for the $(n-1)$-subbraid obtained by deleting strand $i$.
        \end{definition}

        The subbraid $b_S$ is well-defined for every braid $b$ because an isotopy of $b$ that fixes the endpoints restricts to an isotopy of the strands in $S$. Note that deleting strands is not a homomorphism on $B_n$; in a product of braids $ab\in B_n$, the bottom endpoints of strands in $S$ in the braid $a$ occur at positions $\pi_a(S)$, thus $(ab)_S=a_Sb_{\pi_a(S)}$. Moreover, if $S$ is a union of cycles of $\pi_b$, then the closure of $b_S$ is the sublink of the closure of $b$ formed by the corresponding components~\cite[section~2.1]{shinjostoimenow}.


        \begin{definition}[Linking numbers {{\cite[Section~2.6]{Stoimenow1}}}]
            Let $b\in PB_n$ be a pure braid. For distinct strands $i,j$ of $b$, the linking number $\ell_{ij}(b)=\ell_{ji}(b)$ is half the sum of the signs of the crossings between the strands $i$ and $j$ in a diagram of $b$.
        \end{definition}

        The linking number does not depend on the choice of braid diagram because the braid relations do not change the signed number of crossings between two given strands. Moreover, the $ij$-subbraid of $b$ is $\sig{1}^{2\ell_{ij}(b)}\in B_2$ since its letters are exactly the crossings between the strands $i$ and $j$. Since the strands $i$ and $j$ end in the order in which they start, they cross an even number of times, thus $\ell_{ij}(b)$ is an integer. In~\cite{Stoimenow1}, Stoimenow also defined linking numbers for braids that are not pure, using the cycles of the induced permutation, but we restrict only to pure braids in this paper. 

        \begin{remark}[{{\cite[Section 2.2]{OrevkovAutgroup}}}]\label{rem:subraidsarefixedbyartinrelations}
            If $a$ is pure, then $\pi_a(S)=S$, so $(ab)_S=a_Sb_S$ for $a,b\in PB_n$. Hence, for each fixed $S$, the map $b\longmapsto b_S$ is a homomorphism from $PB_n$ to $PB_k$. Also, the closure of $b_S$ is the sublink of the closure of $b$ formed by the components consisting of strands of $S$. Each $\ell_{ij}:PB_n\longrightarrow \Z$ is a homomorphism, and together they identify its abelianisation with $\Z^{\frac{n(n-1)}{2}}$, see also~\cite[section 2.2]{OrevkovAutgroup}.
        \end{remark}

        Linking numbers of pure braids are invariant under conjugation, up to relabelling the strands. This is a well known fact, we give another proof via $2$-subbraids.

        \begin{lemma}\label{lem:subbraidsareconjinv}
            Let $b_1\in PB_n$ be a pure braid. Let $b_2 \in B_n$ such that $b_2=bb_1\inv{b}$, for some $b\in B_n$. Let $S_{b_1}^2, S_{b_2}^2$ denote the sets of $2$-subbraids of $b_1, b_2$ respectively. Then the following are true.
            \begin{enumerate}
                \item $b_2$ is pure and for all $i\neq j$, the $ij$-subbraid of $b_2$ is equal to the $\pi_b(i),\pi_b(j)$-subbraid of $b_1$. 
                \item $S_{b_1}^2=S_{b_2}^2$.
            \end{enumerate}
        \end{lemma}

        \begin{proof}
            In the braid diagram of the word $bb_1\inv{b}$, the strand starting at $i$ reached position $\pi_b(i)$ at the end of $b$. Since $b_1$ is pure, this is the starting and ending position of this strand in $b_1$. Then it is brought back to position $i$ through the braid $\inv{b}$, see Figure~\ref{fig:subbraidsareconjinv}. Hence, $b_2$ is pure and $(b_2)_{\{i,j\}}=pq\inv{p}$, where $p$ is the $2$-subbraid of $b$ formed by the strands $i$ and $j$, and $q$ is the $2$-subbraid of $b_1$ formed by the strands $\pi_b(i)$ and $\pi_b(j)$. Since $B_2$ is isomorphic to the infinite cyclic group $(\Z,+)$, it is abelian, so $pq\inv{p}=q$. In other words, the word $\inv{b}$ is the word $b$ read backwards with inverses of letters, so the crossings of two strands inside $b$ and inside $\inv{b}$ cancel. This proves $(1)$. Since $\pi_b$ is a bijection, $(2)$ follows.
        \end{proof}

        \begin{figure}[h]
                    \centering
                                \includesvg[svgpath = images/, width = 0.3\textwidth]{conjsub-2}
                                \caption{$ij$-subbraid in $b_2=bb_1\inv{b}$}
                                \label{fig:subbraidsareconjinv}\par
        \end{figure}

        \begin{remark}
            We need $b_1$ to be a pure braid in Lemma~\ref{lem:subbraidsareconjinv}. For example in the group $B_3$, let $b_1=\sig{1}$ and $b=\sig{2}$, the sets $S_{b_1}^2$ and $S_{b_2}^2$ are different even though $b_1$ and $b$ are conjugate.
        \end{remark}

    \subsection{Linking in diagonal braids}

        \begin{lemma}\label{lem:diagstrandscrosstwice}
            Let $b\in B_n$ be a diagonal braid. Then $b$ is pure and any pair of distinct strands $i$ and $j$ cross exactly twice in the diagram of the diagonal word $b$.
        \end{lemma}

\begin{figure}[h]
                    \centering
                                \includesvg[svgpath = images/, width = 0.4\textwidth]{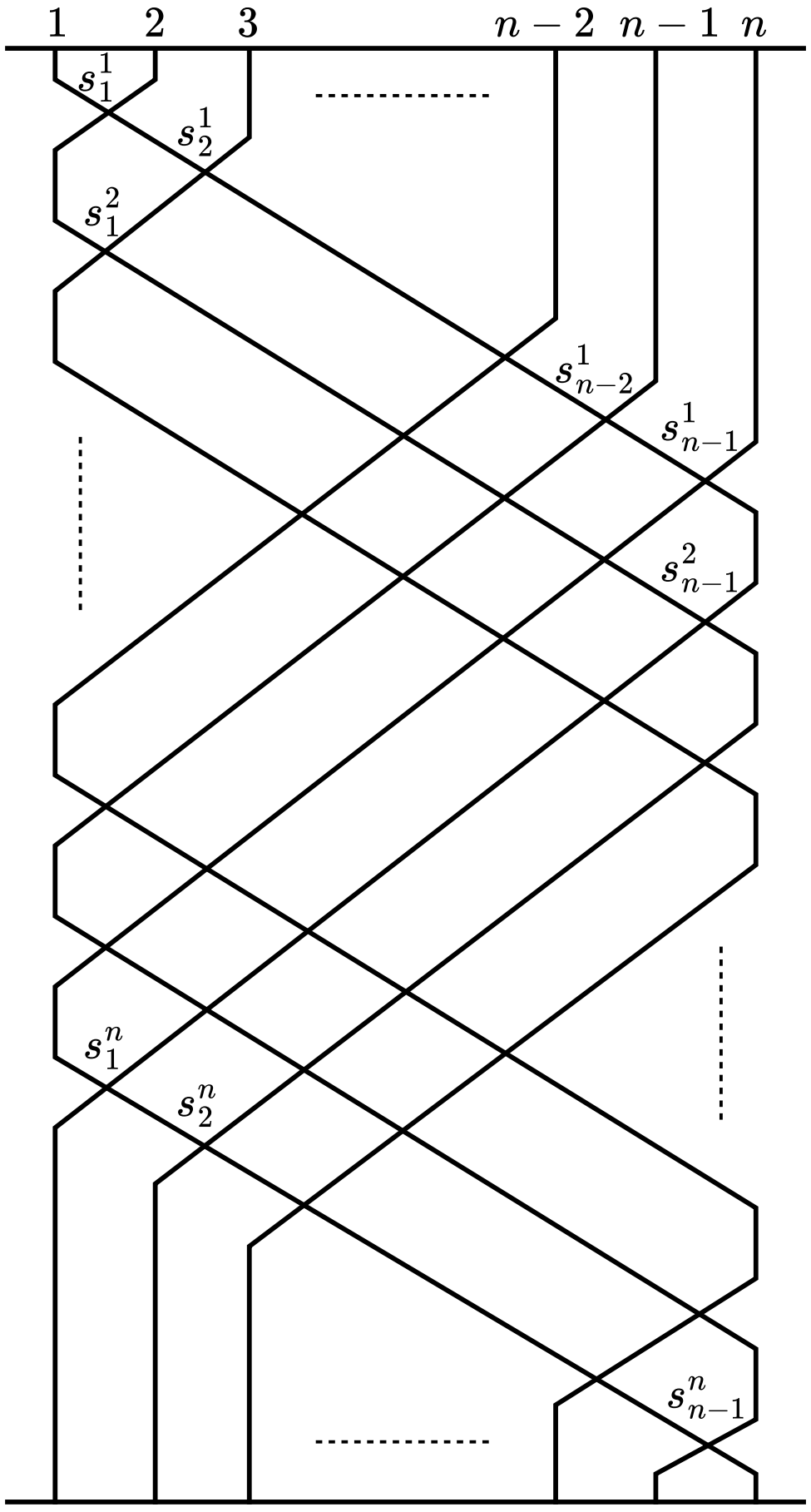}
                                \caption{A diagonal braid $b=\prod_{k=1}^{n}(\sigma_1^{s^1_{k}}\dots \sigma_{n-1}^{s_{k}^{n-1}})$.}
                                \label{fig:diagonalbraid}\par
        \end{figure}

        \begin{proof}
            Let $b=\prod_{k=1}^{n}(\sigma_1^{s^{k}_{1}}\dots \sigma_{n-1}^{s^{k}_{n-1}})$ be a diagonal braid. In each factor of $b$, the strand in position $1$ crosses all the strands, one at each letter, and ends at position $n$. Each of the other strands, moves one position to the left. Hence, at the start of the $k$-th factor, the position $p$ is occupied by the strand $p+k-1$, taken modulo $n$ in $\{1,\dots,n\}$. In particular, the strand $k$ is in position $1$, and the strand $j$ is in position $j-k+1 \pmod{n}$. Thus, their crossing occurs at letter $\sig{f}^{s^k_f}$ with $f\equiv j-k\pmod{n}$. Thus~(see Figure~\ref{fig:diagonalbraid}), the strands $i$ and $j$ cross exactly twice;
            \begin{itemize}
                \item in the $i$-th factor, at the letter $\sig{f}$, with exponent $s_f^i\in \{\pm1\}$, where $f\equiv j-i\pmod{n}$, and
                \item in the $j$-th factor, at the letter $\sig{n-f}$, with exponent $s_{n-f}^j\in \{\pm1\}$, since $i-j\equiv n-f\pmod{n}$.
            \end{itemize}
            Finally, each factor induces the $n$-cycle $p\mapsto p-1 \pmod{n}$ on the endpoints of that factor. So the $n$ factors together induce the identity, and $b$ is pure.
        \end{proof}

        From now, for distinct strands $i,j$ in a diagonal braid $b\in B_n$, the crossing of $i$ and $j$ in the $i$-th factor of $b$ will be called the $ij$-crossing.

        \begin{definition}[Braid Matrix]\label{def:diagbraidmatrix}
            Let $b\in B_n$ be a diagonal braid. We associate to $b$ the $n \times n$ matrix $M_b := (m_{ij})_{1\leq i, j \leq n}$, where if $i \neq j$, $m_{ij}$ is equal to $1$ if the $ij$-crossing is positive and $-1$ if the $ij$-crossing is negative and $m_{ii} = 0$.
        \end{definition}

        By Lemma~\ref{lem:diagstrandscrosstwice}, $m_{ij}=s^i_f$. As $j$ runs over strands other than $i$, the index $f$ runs over $\{1,\dots,n-1\}$, so entries of the matrix $M_b$ record all exponents of $b$. Moreover, every $n \times n$ matrix with zero diagonal entries and off-diagonal entries in $\{\pm1\}$ is the matrix of exactly one diagonal braid word. By the sign convention of Section~\ref{sec:prelims}, strand $i$ passes under strand $j$ in the $ij$-crossing if $m_{ij}=1$ and over $j$ if $m_{ij}=-1$.

        \begin{lemma}\label{lem:subbraidsofdiagbraidsarediag}
            Let $b\in B_n$ be a diagonal braid. Then the subbraid $b_S$ for any $S\subseteq \{1,\dots,n\}$ is diagonal and its braid matrix $M_{b_S}$ is a submatrix of $M_b$ obtained by keeping the rows and columns with indices in $S$.
        \end{lemma}

        \begin{proof}
            Since we can consider $b_S$ by deleting strands that are not in $S$ one at a time, so it suffices to show that the subbraid $b\setminus i$ is a diagonal braid on $n-1$ strands whose matrix is obtained from $M_b$ be deleting the $i$-th row and column. By Lemma~\ref{lem:diagstrandscrosstwice}, every crossing in the $i$-th factor of $b$ involves the strand $i$, so this factor becomes trivial when strand $i$ is deleted. In the $j$-th factor such that $j\neq i$, the strand $j$ starts in position $1$ and crosses every other strand once, as in proof of Lemma~\ref{lem:diagstrandscrosstwice}. After deleting strand $i$, it still starts in position $1$ and crosses each of the remaining $n-2$ strands once. Therefore, this factor becomes a word given by $\sigma_1^{\pm1}\sigma_2^{\pm1}\dots \sigma_{n-2}^{\pm1}$. Hence, $b\setminus i$ is a product of $n-1$ such factors, one for each strand in the order of their indices. This is a diagonal braid on $n-1$ strands. Its crossings are exactly the crossings of $b$ that do not involve strand $i$. Hence, $M_{b\setminus i}$ is obtained from $M_b$ by deleting the $i$-th row and column.
        \end{proof}

        \begin{remark}\label{rem:3-subbraidsofdiagonalbraids}
            For three strands $p<q<r$ of a diagonal braid $b \in B_n$, Lemma~\ref{lem:subbraidsofdiagbraidsarediag} shows that the subbraid $b_{\{p,q,r\}}$ is the diagonal braid on three strands with braid matrix consisting exactly of entries $m_{pq}, m_{pr},m_{qr},m_{qp},m_{rp},m_{rq}$. By Lemma~\ref{lem:diagstrandscrosstwice}, the first factor of $b_{\{p,q,r\}}\in B_3$ consists of crossings of the strand $p$ with strands $q,r$; the second factor consists of crossings of strand $q$ with strands $r,p$; and the third factor has crossings of strand $r$ with strands $p,q$, in this order. Thus we can write a $3$-subbraid of a diagonal braid $b\in B_n$ precisely as follows
            \[
                b_{\{p,q,r\}}=(\sigma_1^{m_{pq}}\sigma_2^{m_{pr}})(\sigma_1^{m_{qr}}\sigma_2^{m_{qp}})(\sigma_1^{m_{rp}}\sigma_2^{m_{rq}}).
            \]
        \end{remark}

        \begin{definition}[Hopf-linked and Unlinked strands]\label{def:hopflinkedstrands}
            A pair of strands $i$ and $j$ in a diagonal braid $b \in B_n$ are said to be Hopf-linked if the $ij$-crossing and $ji$-crossing have the same sign, that is, if $\ell_{ij}(b)=\pm1$, and unlinked if they have opposite signs, that is, if $\ell_{ij}(b)=0$.~(see Fig~\ref{fig:ioverj}$-$\ref{fig:under-over}).
        \end{definition}

        \begin{definition}[Linking Matrix]\label{def:linkingmatrix}
            The linking matrix of a diagonal braid $b\in B_n$ is the symmetric matrix $L_b\coloneqq \frac{1}{2}(M_b+M_b^{\top})$, whose off-diagonal entries are the linking numbers $\ell_{ij}(b)$.
        \end{definition}
        
        Note that the closure of a pair of Hopf-linked strands is the Hopf link and the closure of a pair of unlinked strands is the two-component unlink. Indeed, the $ij$-subbraids they form are $\sig{1}^{\pm2}$ and the trivial braid, respectively. In particular, for every diagonal braid $b$ we have that
        \[
            \ell_{ij}(b)\in\{-1,0,1\}, \quad \text{for all } i\neq j.
        \]

        \begin{figure}[h]
                        \centering
                        
                        \begin{multicols}{2}
                            \includesvg[svgpath = images/, width = 0.12\textwidth]{ioverj}
                            \caption{$i$ passing completely over $j$}
                            \label{fig:ioverj}\par
                            \includesvg[svgpath = images/, width = 0.12\textwidth]{iunderj}
                            \caption{$i$ passing completely under $j$}
                            \label{fig:iunderj}\par
                            \end{multicols}
                            \end{figure}
                            \begin{figure}[h]
                            \begin{multicols}{2}
                            \includesvg[svgpath = images/, width = 0.12\textwidth]{over-under}
                            \caption{$i$ is over then under $j$}
                            \label{fig:over-under}\par
                            \includesvg[svgpath = images/, width = 0.12\textwidth]{under-over}
                            \caption{$i$ is under then over $j$}
                            \label{fig:under-over}\par
                        \end{multicols}
                    \end{figure}

        
        \begin{lemma}\label{lem:cycliclinking}
            Let $s\in \{\pm1\}^{n-1}$. Two strands $i,j \in \{1,\dots,n\}$ of $b_s$ with $\left|i-j\right|=k$ are Hopf-linked exactly when $s_k=s_{n-k}$, and they are unlinked otherwise.
        \end{lemma}

        \begin{proof}
            Suppose the two strands have label $i,j$ and let $k\in \{1,\dots,n-1\}$ such that $j\equiv i+k\pmod{n}$. Since $b_s$ is special diagonal, all diagonal factors have the same sign sequence and Lemma~\ref{lem:diagstrandscrosstwice} gives $m_{ij}=s_k$ and $m_{ji}=s_{n-k}$. Thus,
            \[
                \ell_{ij}(b)=\frac{1}{2}(m_{ij}+m_{ji})=\frac{1}{2}(s_k+s_{n-k}).
            \]
        \end{proof}

        \begin{remark}\label{rem:circulantmatrices}
            For a special diagonal braid $b_s$, with $s\in \{\pm1\}^{n-1}$, put $c_k\coloneqq \frac{1}{2}(s_k+s_{n-k})$ for $1\leq k<n$. The proof above shows that the braid matrix $M_{b_s}$ and the linking matrix $L_{b_s}$ are circulant. The $ij$-entries depend only on $j-i \pmod{n}$. Since $c_k=c_{n-k}$, define the set
            \[
                I_{b_s}\coloneqq \{k\in \{1,\dots,\lfloor n/2\rfloor \}:s_k=s_{n-k}\}.
            \]
            The strands $i,j$ are Hopf-linked if and only if $\left|j-i\right|\equiv k \pmod{n}$ for some $k\in I_{b_s}$ and their linking number is then $s_k$.
        \end{remark}

        \begin{definition}[Unlinked braid]\label{def:unlinkedbraid}
            A braid $b\in B_n$ is said to be unlinked if for every distinct pair of strands $1\leq i,j\leq n$, the $ij$-subbraid is trivial in $B_2$.
        \end{definition}

        \begin{theorem}\label{thm:unlinkedSDBs}
            Let $b=(\sigsi{1}\dots \sigsi{n-1})^n$ be a special diagonal braid. 
            \begin{enumerate}
                \item $b$ is unlinked if and only if $s_k=-s_{n-k}$ for all $k\in \{1, \dots, n-1\}$, that is, $b=(\sigsi{1}\sigsi{2}\dots \sigma_{n-2}^{-s_2}\sigma_{n-1}^{-s_1})^n$.
                \item If $n$ is even then no special diagonal braid in $B_n$ is unlinked.
            \end{enumerate}
        \end{theorem}

        \begin{proof}
        \begin{enumerate}
            \item Suppose $b$ is unlinked and let $1\leq i,j \leq n$. By definition~\ref{def:hopflinkedstrands} $m_{ij}=-m_{ji}$. By proof of Lemma~\ref{lem:cycliclinking},
            \[
                m_{ij}=s_{j-i} \qquad m_{ji}=s_{n-(j-i)}.
            \]
            Therefore, $s_{n-(j-i)}=-s_{j-i}$. Taking $i=1$ and $j=k+1$ shows that $s_{n-k}=-s_k$ for every $1\leq k<n$. Conversely, suppose that $s_{n-k}=-s_k$ for every $1\leq k<n$. For any $1\leq i<j\leq n$, we get analogously 
            \[
                m_{ji}=s_{n-(j-i)}=-s_{j-i}=-m_{ij}.
            \]
            Therefore, strands $i$ and $j$ are unlinked. Since the pair was arbitrary, $b$ is unlinked.
            
            \item If $n$ is even, then strands $i$ and $i+\frac{n}{2} \pmod{n}$ are Hopf-linked for all $i\in \{1,\dots,n\}$ because $c_{\frac{n}{2}}=s_{\frac{n}{2}}\neq0$.
        \end{enumerate}    
        \end{proof}

    \subsection{Brunnian diagonal braids}

        A \textit{Brunnian link} is a tame link of $n$ closed curves in $\Rbb^3$ such that deleting any curve gives a trivial link of $n-1$ unknotted components, see~\cite{Rolfsenknotsandlinks}. A Brunnian braid is defined in an analogous way.

        \begin{definition}[Brunnian braid]\label{def:brunnian}
            A braid $b\in B_n$ is called Brunnian if deleting any strand gives the trivial braid on $n-1$ strands, that is, $b\setminus i \in B_{n-1}$ is the identity braid.
        \end{definition}

        The identity braid on $n$ strands is trivially Brunnian.

        \begin{example}[Borromean braids]\label{ex:borromeanbraids}
            The special diagonal braids $(\sigma_1\sigma_2^{-1})^3$ and $(\sigma_1^{-1}\sigma_2)^3$ are unlinked by Theorem~\ref{thm:unlinkedSDBs} since $s_1=-s_2$. The braids are non-trivial because both their closures are the Borromean rings. Hence these special diagonal braids are Brunnian. Also, note that these braids are not equal in $B_3$.
        \end{example}

        For $n=2$, there are only two special diagonal braids, namely $(\sigma_1^{\pm1})^2$ (see figures~\ref{fig:over-under},\ref{fig:under-over}) whose closures are the positive and negative Hopf-links with two components. Deleting one strand gives a braid on a single strand which is trivial. For $n\geq 3$, we show that the Borromean braids from example~\ref{ex:borromeanbraids} are the only Brunnian braids. 

        \begin{theorem}\label{thm:brunnianspecialdiagonal}
            For $n>3$, there are no non-trivial Brunnian special diagonal braids on $n$ strands.
        \end{theorem}

        \begin{proof}
            Let $n>3$ and $b \in B_n$ be a special diagonal braid. If $n$ is even, then the strands $i$ and $i+\frac{n}{2} \pmod{n}$ are Hopf-linked by the proof of Theorem~\ref{thm:unlinkedSDBs}, part~$(2)$. If $n$ is odd and $b$ is not an unlinked braid, then it contains a pair of Hopf-linked strands. Deleting a strand different from the pair does not give a trivial braid.
            
            Suppose $n$ is odd and $b=(\sigsi{1}\dots \sigsi{n-1})^n$ is an unlinked special diagonal braid. Let $S := \{\, i : 2\leq i\leq \tfrac{n-1}{2},\ s_i\neq s_1 \,\}$. If the set $S$ is empty, put $r=\frac{n+3}{2}$, and $r=k+1$ with $k=\min S$ otherwise. By remark~\ref{rem:3-subbraidsofdiagonalbraids}, the $3$-subbraid formed by the strands $1,2,r$ is $b_{\{1,2,r\}}=(\sigma_1^{m_{12}}\sigma_2^{m_{1r}})(\sigma_1^{m_{2r}}\sigma_1^{m_{21}})(\sigma_2^{m_{r1}}\sigma_2^{m_{r2}})$. By Lemma~\ref{lem:cycliclinking}, 
            \[
                m_{12}=s_1, \quad m_{1r}=s_{r-1}, \quad m_{2r}=s_{r-2}, \quad m_{21}=s_{n-1}, \quad m_{r1}=s_{n-r+1}, \quad m_{r2}=s_{n-r+2}.
            \]
            By Theorem~\ref{thm:unlinkedSDBs}, $s_{n-l}=-s_l$, for all $l$. If $S=\emptyset$ then since $\frac{n-1}{2}\geq 2$, it follows that $s_{\frac{n-1}{2}}=s_1$. If $S\neq \emptyset$, then $s_{k-1}=s_1=-s_k$ because $k$ is minimum. In both cases, $s_{r-2}=s_1$ and $s_{r-1}=-s_1$. Finally, using $s_{n-l}=-s_l$, we obtain the exponents above as $s_1,-s_1,s_1,-s_1,s_1,-s_1$ and hence $b_{\{1,2,r\}}=(\sigma_1^{s_1}\sigma_2^{-s_1})^3$ which is a Borromean braid so it is non-trivial.
        \end{proof}

        \begin{theorem}\label{thm:brunniandiagonal}
            For $n>3$, there are no non-trivial Brunnian diagonal braids on $n$ strands.
        \end{theorem}

        \begin{proof}
            Let $n>3$ and suppose that $b\in B_n$ is a Brunnian diagonal braid. From proof of Theorem~\ref{thm:brunnianspecialdiagonal}, every $2$-subbraid of $b$ must be trivial. Hence, every pair of strands of $b$ is unlinked and the same strand passes over at both of its crossings. Write $j\succ i$ when the strand $j$ passes over $i$ in the $ij$-subbraid. For every pair of strands $i,j$, either $i\succ j$ or $j \succ i$, that is, $\succ$ is a tournament on $\{1,\dots,n\}$.
                
            Let $i<j<k$ be three strands such that $i\succ j \succ k \succ i$. Then by proof of Theorem~\ref{thm:brunnianspecialdiagonal}, the $3$-subbraid formed by $i,j,k$ is given by $b_{\{i,j,k\}}=(\sigma_{1}\sigma_{2}^{-1})^3$ and the opposite cyclic order of linking gives the subbraid $b_{\{i,j,k\}}=(\sigma_{1}^{-1}\sigma_{2})^3$. Their closures are the Borromean rings so these subbraids are non-trivial and deleting a strand different from $i,j,k$ would give a non-trivial braid. Hence no such cyclic linking order in three strands is possible, so for strands $i,j,k \in \{1, \dots ,n\}$, if $i \succ j \succ k$, then $i \succ k$.

            Thus the tournament $\succ$ is transitive. A transitive tournament is a strict total order, so $\succ$ orders all $n$ strands linearly. Let $i$ be its maximum, that is $i\succ j$ for all $j\neq i$. The strand $i$ passes over every other strand, so it can be isotoped into a layer above the remaining strands and further to the straight strand in position $i$ since $b$ is pure. Hence the braid $b$ is the image of $b\smallsetminus i$ under the inclusion $B_{n-1}\hookrightarrow B_n$ that inserts a trivial strand in position $i$. Since $b$ is Brunnian, $b\setminus i$ is trivial and therefore $b$ is trivial which is a contradiction.
        \end{proof}

        If two braid words represent the same braid, then deleting the same strands from both gives two words for the same braid. Indeed, deleting a strand turns each Artin relation into another Artin relation or into a trivial identity and the remaining strands retain their labels. For pure braids this is the standard homomorphism $PB_n\longrightarrow PB_{n-1}$ that deleted a strand~\cite{BirmanBrendleBraids}. Thus, equal braids have equal sub-braids on the same strands. 

        \begin{corollary}\label{cor:nontriviality}
            Every special diagonal braid is non-trivial.
        \end{corollary}
        \begin{proof}
            If a special diagonal braid $b_s\in B_n$ is not unlinked, it has a Hopf-linked pair of strands that forms a $2$-subbraid given by $\sigma_1^{\pm2}\neq \id$ in $B_2$. By Theorem~\ref{thm:unlinkedSDBs} this always holds for even $n$. If $b_s$ is unlinked then $n$ is odd and by the proof of Theorem~\ref{thm:brunnianspecialdiagonal}, it has a $3$-subbraid that is a Borromean braid, so it is non-trivial. Therefore $b_s$ is not the trivial braid.
        \end{proof}

        \begin{theorem}\label{thm:distinct}
            For $n\geq 2$, let $s,t \in \{\pm 1\}^{n-1}$ be two sign sequences with $s\neq t$. Let $b_s,b_t \in B_n$ be special diagonal braids associated to $s$ and $t$, then $b_s \neq b_t$.
        \end{theorem}

        \begin{proof}
            Let $n\geq 2$ and $s,t \in \{\pm1\}^{n-1}$ be two distinct sign sequences. Let $b_s=(\sigsi{1}\dots \sigsi{n-1})^n$ and $b_t=(\sigma_1^{t_1}\dots \sigma_{n-1}^{t_{n-1}})^n$ be special diagonal braids on $n$ strands associated to $s$ and $t$, respectively. If $\sum_ks_k \neq \sum_kt_k$, the exponent sums of $b_s$ and $b_t$ are different, so $b_s\neq b_t$. Suppose $\sum_ks_k = \sum_kt_k$. Let $i$ be the smallest index for which $s_i\neq t_i$. 
            
            If $s_{n-i}=t_{n-i}$, then the $2$-subbraids formed by strands $1$ and $i+1$ are distinct in $b_s$ and $b_t$: one is unlinked and the other is Hopf-linked. If $s_{n-i}\neq t_{n-i}$, then $i\leq n-i$ and each of the $2$-subbraids ${(b_s)}_{\{1,i+1\}}$ and ${(b_t)}_{\{1,i+1\}}$ is either unlinked or Hopf-linked. If they are both Hopf-linked, then one of them is the braid $\sigma_1^2 \in B_2$ and the other is $\sigma_1^{-2}\in B_2$. They are distinct and so $b_s\neq b_t$. If they are both unlinked, then ${(b_s)}_{\{1,i+1\}}= {(b_t)}_{\{1,i+1\}}$. Since the $2$-subbraid formed by strands $1,i+1$ is unlinked, $s_i=-s_{n-i}$. Hence $i<n-i$ and since $s_i \neq t_i$ and $s_{n-i}\neq t_{n-i}$, we have $t_i=-s_i$ and $t_{n-i}=s_i$. Let $j$ be the largest positive multiple of $i$ with $j<n$ such that for every positive multiple $k$ of $i$ with $k\leq j$,
            \[
                s_k=s_i, \qquad s_{n-k}=-s_i, \qquad t_k=-s_i, \qquad t_{n-k}=s_i.\tag{1}\label{eq:1}
            \]
            For $j=i$, the above equalities hold and so such a $j$ exists. For $k=j$, we have $s_{n-j}=-s_i$ and $s_{n-j}\neq t_{n-j}$. Hence $n-j \geq i$ by the choice of $i$, and $n-j\neq i$ because $s_i\neq -s_i$. Thus, $j+i<n$.
            
            Consider the $3$-subbraid formed by strands $1, i+1$ and $n-j+1$. By Remark~\ref{rem:3-subbraidsofdiagonalbraids}, 
            \[
                (b_s)_{\{1,i+1,n-j+1\}}=(\sigma_1^{s_i}\sigma_2^{s_{n-i}})(\sigma_{1}^{s_{n-j-i}}\sigma_2^{s_{n-i}})(\sigma_1^{s_i}\sigma_2^{s_{j+i}}),
            \]
            and
            \[
                (b_t)_{\{1,i+1,n-j+1\}}=(\sigma_1^{t_i}\sigma_2^{t_{n-i}})(\sigma_1^{t_{n-j-i}}\sigma_2^{t_{n-i}})(\sigma_1^{t_i}\sigma_2^{t_{j+i}}).
            \]
            If $b_s=b_t$, then the $3$-subbraids above must be equal. Since $s_i \neq t_i$, and $s_{n-i}\neq t_{n-i}$, we obtain the following by substituting and equating the $3$-subbraids as above;
            \[
                (\sigma_1^{s_i}\sigma_2^{-s_i})(\sigma_1^{s_{n-j-i}}\sigma_2^{-s_i})(\sigma_1^{s_i}\sigma_2^{s_{j+i}})=(\sigma_1^{-s_i}\sigma_2^{s_i})(\sigma_1^{t_{n-j-i}}\sigma_2^{s_i})(\sigma_1^{-s_i}\sigma_2^{t_{j+i}})\tag{2}\label{eq:2}
            \]
            Suppose first that $s_{n-j-i}=t_{n-j-i}$. If $s_{n-j-i}=-s_i$, the RHS in~\ref{eq:2} becomes
            \begin{align}
                \text{RHS}\notag&=(\sigma_1^{-s_i}\sigma_2^{s_i})(\sigma_1^{-s_i}\sigma_2^{s_i})(\sigma_1^{-s_i}(\sigma_2^{s_i}\sigma_2^{-s_i})\sigma_2^{t_{j+i}})\\\notag
                &=(\sigma_1^{-s_i}\sigma_2^{s_i})(\sigma_1^{-s_i}\sigma_2^{s_i})(\sigma_1^{-s_i}\sigma_2^{s_i})\sigma_2^{-s_i}\sigma_2^{t_{j+i}}\\\notag
                &=(\beta_{\text{borr}}) \sigma_2^{-s_i}\sigma_2^{t_{j+i}}.\notag
            \end{align}
            where $\beta_{\text{borr}}$ is one of the two special diagonal Borromean braids on three strands, see Example~\ref{ex:borromeanbraids}. On the other hand, the LHS in~\ref{eq:2} becomes
            \begin{align}
                \text{LHS}\notag&=(\sigma_1^{s_i}\sigma_2^{-s_i})(\sigma_1^{-s_i}\sigma_2^{-s_i})(\sigma_1^{s_i}\sigma_2^{s_{j+i}})\\\notag
                &=(\sigma_1^{s_i}\sigma_2^{-s_i})(\sigma_1^{-s_i}\sigma_2^{-s_i})(\sigma_1^{s_i}(\sigma_2^{s_{i}}\sigma_2^{-s_{i}})\sigma_2^{s_{j+i}})\\\notag
                &=(\id)\sigma_2^{-s_{i}}\sigma_2^{s_{j+i}}.\notag
            \end{align}
            Since LHS$=$RHS, 
            \[
                (\beta_{\text{borr}}) \sigma_2^{-s_i}\sigma_2^{t_{j+i}}=(\id)\sigma_2^{-s_{i}}\sigma_2^{s_{j+i}}
            \]
            If $t_{j+i}=s_{j+i}$, then $\beta_{\text{borr}}=\id$ which is false. If $t_{j+i}\neq s_{j+i}$, then the exponent sums of LHS and RHS are different, which is also a contradiction. Thus, the $3$-subbraids are not equal.
            If $s_{n-j-i}=s_i$, LHS$=(\beta_{\text{borr}}) \sigma_2^{s_i}\sigma_2^{s_{j+i}}$ and RHS$=(\id)\sigma_2^{s_{i}}\sigma_2^{t_{j+i}}$ which is analogous to the previous case, so is a contradiction.
            
            Finally, suppose that $s_{n-j-i}\neq t_{n-j-i}$. The exponent sums of LHS and RHS in~\ref{eq:2} are $s_{n-j-i}+s_{j+i}$ and $-s_{n-j-i}+t_{j+i}$. They are equal only if $s_{j+i}=-s_{n-j-i}$ and $t_{j+i}=s_{n-j-i}$. If $s_{n-j-i}=s_i$, then LHS$=(\sigma_1^{s_i}\sigma_2^{-s_i})^3$ and RHS$=(\sigma_1^{-s_i}\sigma_2^{s_i})^3$, which are different by Example~\ref{ex:borromeanbraids}. If $s_{n-j-i}=-s_i$, then $s_{j+i}=s_i$, $t_{j+i}=-s_i$ and $t_{n-j-i}=s_i$ so~\ref{eq:1} holds for $k=j+i<n$, which contradicts the choice of $j$.
            Therefore $b_s\neq b_t$ since their labelled $3$-subbraids are not equal for the chosen strands. 
        \end{proof}

        As an immediate corollary of Theorem~\ref{thm:distinct}, we obtain the exact count for unlinked special diagonal braids on odd number of strands.

        \begin{corollary}\label{cor:distinctimpliescounting}
            If $n$ is odd then there are exactly $2^{\frac{n-1}{2}}$ unlinked special diagonal braids in $B_n$.
        \end{corollary}

\section{Split Braids}

        \begin{definition}[{\cite{splithhumphries}}]
            Let $n\geq 2$. For $i \in \{1, 2, \hdots, n-1\}$, let $B_n^i$ be the subgroup of $B_n$ generated by $\sigma_1, \hdots, \sigma_{i-1}, \sigma_{i+1}, \hdots, \sigma_{n-1} $.  
            A braid $\alpha \in B_n$ is a \textbf{split braid} if it is conjugate into $B_n^i$ for some $i \in \{1, \dots, n-1\}$, that is, if $\inv{\eta}\alpha \eta \in B_n^i$ for some $\eta \in B_n$. Otherwise, $\alpha$ is non-split.
        \end{definition}

        A split braid gives rise to a split link~\cite{splithhumphries}. The property of being split is preserved under conjugation and taking powers.
        
        We show that every non-zero power of a braid that induces a cyclic permutation on its endpoints is non-split. As a corollary, we obtain the result for special diagonal braids. The proof uses canonical reduction systems of braids and pairwise linking numbers of strands. The preliminary theory of reduction systems of braids is recalled in the following section.
    
    \subsection{Nielsen-Thurston theory for braids}
        
        Consider the isotopy classes $[C]$ of simple closed curves in the interior of the $n$-punctured disk $D_n$ that are not homotopic to a point or to a single puncture. We assume that the curve is non-peripheral, that is, it is not homotopic to the boundary of the disk. Equivalently, the curve encloses more than one and fewer than $n$ punctures; such curves are called \textbf{non-degenerate}~\cite[Section 6]{BasicresultsBGs}. Two such classes $[C]$ and $[D]$ are disjoint if there exist disjoint representatives $c\in [C]$ and $d \in [D]$. From here on, we call such a class a \textbf{curve} $C$, and write $P(C)\subseteq\{1, \dots,n\}$ for the set of punctures enclosed by $C$. If two curves $C$ and $D$ are disjoint, then $P(C)$ and $P(D)$ are either disjoint or nested. If these disjoint curves satisfy $P(C)=P(D)$, then $C=D$ since the annulus between them does not contain any punctures.

        A \textbf{family of curves} in $D_n$ is a finite set of pairwise disjoint curves. By the Nielsen-Thurston classification of mapping classes of surfaces of finite type, each mapping class is of at least one of three types; periodic, reducible or pseudo-Anosov. We write this classification for the case of braid groups on $n$ strands following~\cite{BirLubMcCarthy}, \cite{Br&NLClassification}, \cite{garsidereductionjuan} and \cite{BasicresultsBGs}.

        We apply this classification using the mapping class interpretation for a braid and multiplication convention of section~\ref{sec:prelims}. We write $\alpha(C)$ for the curve obtained by transporting $C$ from top to bottom through $\alpha$, so $(\alpha\beta)(C)=\beta(\alpha(C))$. This is the inverse of the mapping class action obtained from the bottom-to-top point motion used earlier. With this convention, if $\alpha$ preserves a family of curves $\cF$, then $\inv{\eta}\alpha \eta$ preserves $\eta(\cF)$ for every $\eta \in B_n$, see~\cite{BasicresultsBGs}. In particular, $P(\alpha(C))=\pi_{\alpha}(P(C))$. A curve is \textbf{round} if it is isotopic in $D_n$ to a geometric circle~\cite{garsidereductionjuan}; it encloses a set of consecutive punctures and is determined by this set.

        The braid group is torsion-free; for $n\geq3$, its center is generated by the full twist is given by $Z(B_n) = \langle \Delta_n^2 \rangle$, where the half-twist is given by $\Delta_n=
        (\sigma_{1})(\sigma_{2} \sigma_{1}) \dots (\sigma_{n-1} \sigma_{n-2} \dots \sigma_2\sigma_{1})$. A braid $b \in B_n$ is \textbf{periodic} if $b^m=\Delta_n^p$ for some $m \neq 0$ and $p \in \Z$. A braid $b\in B_n$ is \textbf{pseudo-Anosov} if it preserves a pair of transverse measured foliations of $D_n$, scaling one of them by some $\lambda>1$ and the other by $\inv{\lambda}$~(see \cite{ThurstonWill},\cite{BasicresultsBGs}); then no non-zero power of $b$ fixes a curve. A braid is said to be \textbf{reducible} if it preserves a non-empty family of curves. Such a family $\cR$ is called a \textbf{reduction system} for $b$, and a curve $C$ with $b^m(C)=C$ for some $m>0$ is called a \textbf{reduction curve} for $b$. A pseudo-Anosov braid is neither periodic nor reducible, while a periodic braid may be reducible. One example is the full twist $\Delta_n^2$ that fixes every curve. Hence every braid has exactly one of the three Nielsen-Thurston types: periodic, pseudo-Anosov or reducible and non-periodic~\cite[Theorem 6.1]{BasicresultsBGs}.

        \begin{lemma}[{{\cite[Lemma~2.1-2.3]{rootofbraidunique}}}]\label{lem:NTtypeofpowers}
            Let $b\in B_n$ and $m\neq0$. Then $b$ and $b^m$ have the same Nielsen-Thurston type.
        \end{lemma}

        A reduction curve $r$ for $b\in B_n$ is \textbf{essential} if every reduction curve for $b$ is disjoint from $r$~\cite[Section 6]{BasicresultsBGs}. Birman, Lubotzky and McCarthy proved that the set of all essential reduction curves of $b$ is itself a reduction system for $b$, along which a suitable power of $b$ decomposes into periodic and pseudo-Anosov components; the set is contained in every such reduction system~\cite{BirLubMcCarthy}. This system is called the Canonical Reduction System of $b$, denoted $\text{CRS}(b)$. Formally,

        \begin{definition}[{{\cite[Section 6]{BasicresultsBGs}}}]
            Let $b\in B_n$. The \textbf{Canonical Reduction System} of $b$, denoted $\text{CRS}(b)$, is the set of all essential reduction curves for $b$.
        \end{definition}

        In particular, $\text{CRS}(b)$ is a family of curves preserved by $b$ and $\text{CRS}(b)\neq \emptyset$ if and only if $b$ is reducible and non-periodic~\cite{BirLubMcCarthy},~\cite{crscumplido}. This is the sense from~\cite{BirLubMcCarthy} in which $\text{CRS}(b)$ is canonical.

        \begin{lemma}[{{\cite[Lemma 2.6]{BirLubMcCarthy}}}]\label{crsispreserved}
            Let $b\in B_n$ be a braid on $n$ strands. Then,
            \begin{enumerate}
                \item $\text{CRS}(b)=\text{CRS}(b^m)$, for all $m\neq 0$.
                \item $\text{CRS}(\inv{\eta}b\eta)=\eta(\text{CRS}(b))$, for all $\eta\in B_n$.
            \end{enumerate}
        \end{lemma}
        Part~$(2)$ is stated in~\cite{BirLubMcCarthy} with the opposite convention for products. In particular, every braid commuting with $b$ preserves $\text{CRS}(b)$.

        \begin{definition}[{{\cite[Section 3]{rootofbraidunique}}}]
            Let $\cR$ be a family of curves in $D_n$. A curve $c\in \cR$ is \textbf{outermost} if no other curve of $\cR$ encloses it. 
        \end{definition}

        \begin{remark}\label{rem:outercurves}
            Outermost curves are pairwise non-nested, so the sets of punctures they enclose are pairwise disjoint.
        \end{remark}

        Let $b\in B_n$ preserve a family of curves $\cF$. By~\cite{BasicresultsBGs}, there exists $\eta \in B_n$ such that $\eta(\cF)$ consists of round curves. Then, $\inv{\eta}b\eta$ preserves $\eta(\cF)$. Now, let $\cC=\{C_1,\dots ,C_g\}$ be a family of round, pairwise non-nested curves preserved by $b$. Following~\cite{rootofbraidunique}and~\cite{BasicresultsBGs}, $b$ can be drawn so that the disks bounded by $C_1, \dots, C_g$ sweep out \textbf{tubes}, which behave like fat strands, that is, if $b$ preserves a larger family of round curves, then nested curves sweep out nested tubes. Collapsing each of these disks to a point gives a disk with one puncture for each tube and one for each puncture outside the tubes. The braid induced by $b$ on it is the \textbf{external braid} $b_{ext}$, called the \textbf{tubular braid} in~\cite{rootofbraidunique}, and the braids induced by $b$ inside the tubes are its \textbf{interior braids}. The permutation braid induced by $b_{ext}$ is the permutation by which $b$ permutes the tubes and the punctures outside them. $b \mapsto b_{ext}$ is a homomorphism on the subgroup of braids preserving $\cC$~\cite{rootofbraidunique}. In particular, $(b^m)_{ext}=(b_{ext})^m$ which we write $b^m_{ext}$. We obtain the case for  outermost curves from the general results in~\cite{BirLubMcCarthy} as follows;

        \begin{theorem}[{{\cite[Lemma~2.6-3,4]{BirLubMcCarthy},see also \cite{BasicresultsBGs}\cite{GonzalesMenesesandWiest}}}]\label{thm:externalnielsen}
             Let $b \in B_n$ be reducible and non-periodic. Suppose that the outermost curves of $\text{CRS}(b)$ are round. Then, the external braid $b_{ext}$ is periodic or pseudo-Anosov.
        \end{theorem}

        The components are induced by $b^m$, for some $m>0$ such that it fixes every curve of $\text{CRS}(b)$; the outermost one is $b^m_{ext}$ and so we get $b_{ext}$ is periodic (pseudo-Anosov) if and only if $b^m_{ext}$ is periodic (resp. pseudo-Anosov). 



    \subsection{Splitting curves}

        Suppose $\eta \in PB_n$ is a pure braid such that it preserves a family of curves. A consequence of the decomposition of disk $D_n$ discussed in~\cite[Section 3]{rootofbraidunique} and~\cite{GonzalesMenesesandWiest} is the following.

        \begin{lemma}\label{lem:externallinking}
            Let $\eta \in PB_n$ be a pure braid on $n$ strands. Suppose $\eta$ preserves a family $\cC=\{C_1,\dots,C_g\}$ of round, pairwise non-nested curves with $X_k=P(C_k)$, the punctures enclosed by $C_k$. Then, $\eta_{ext}$ is pure and for $k\neq k'$, $\ell_{pq}(\eta)=\ell_{kk'}(\eta_{ext})$ for all $p\in X_k$ and $q \in X_{k'}$. 
        \end{lemma}

        \begin{proof}
            Since $\eta$ is pure, it maps every tube to itself so $\eta_{ext}$ is pure. In the tubular braid induced by $\eta$ and $\cC$, crossing between strands of different tubes arise only from the crossings of the tubes. Moreover, each crossing of the tubes $k$ and $k'$ contributes exactly one crossing between every strand of tube $k$ and every strand of tube $k'$. These crossings are of the same sign. It follows that the crossings between the strands starting at punctures $p$ and $q$ are in one to one correspondence to the crossings between the strands $k$ and $k'$ of $\eta_{ext}$, with the same signs. Therefore, $\ell_{pq}(\eta)=\ell_{kk'}(\eta_{ext})$.
        \end{proof}

        \begin{definition}[Splitting Curves]
            Let $L \sqcup R = \{1, \dots, n\}$ be a partition of $n$ punctures into two non-empty sets such that at least one of them has at least two elements. Suppose a braid $b\in B_n$ fixes a curve $c_L$ enclosing exactly $L$ if $\#(L)\geq 2$, and a curve $c_R$ enclosing exactly $R$ if $\#(R)\geq2$. Assume these curves are disjoint whenever both are defined. They are called \textbf{splitting curves} for the braid $b$.
        \end{definition}

        \begin{lemma}\label{lem:splitisred}
            Let $n\geq 3$. If a braid $b\in B_n$ is split, then it is reducible. If $b$ is pure then $\ell_{pq}(b)=0$ for all $p\in L$ and $q\in R$.
        \end{lemma}

        \begin{proof}
            Suppose $b\in B_n$ is split. By definition of a split braid, there exist $b'\in B_n$ and $1\leq i<n$ such that $\beta=\inv{b'}bb'\in B_n^i$. Let $\gamma_L$ and $\gamma_R$ be round curves enclosing the punctures $\{1,\dots,i\}$ and $\{i+1,\dots,n\}$, respectively. Since $\beta\in B_n^i$, it fixes both $\gamma_L$ and $\gamma_R$ because strands $p,q$ never cross each other if $p \in \{1, \dots,i\}$ and $q\in \{i+1,\dots ,n\}$. Hence, $b=b'\beta\inv{b'}$ fixes the curves $c_L=\inv{b'}(\gamma_L)$ and $c_R=\inv{b'}(\gamma_R)$. Since $c_L$ and $c_R$ are the images of disjoint curves under a homeomorphism, they are disjoint themselves. Moreover, $c_L$ and $c_R$ enclose the punctures $L=\pi_{b'}^{-1}(\{1,\dots,i\})$ and $R=\pi_{b'}^{-1}(\{i+1,\dots,n\})$, respectively. As $|L|=i$, $|R|=n-i$ and $n\geq 3$, at least one of $L$ and $R$ contains at least two punctures, and since $1\leq i<n$ it contains at most $n-1$. The corresponding curve is therefore a non-degenerate reduction curve for $b$, so $b$ is reducible.

            Suppose $b$ is pure. Then $\beta$ is pure as well. Suppose $p\in L$ and $q\in R$. Then $\pi_{b'}(p)\leq i <\pi_{b'}(q)$. Since $\beta\in B^i_n$, it can be written as a word in $\sigma_1,\dots,\sigma_{i-1},\sigma_{i+1},\dots,\sigma_{n-1}$. In such a word no crossing involves one strand starting in $\{1,\dots,i\}$ and one starting in $\{i+1,\dots,n\}$, so the strands of $\beta$ starting at $\pi_{b'}(p)$ and $\pi_{b'}(q)$ never cross, and $\ell_{\pi_{b'}(p)\pi_{b'}(q)}(\beta)=0$. Applying part~$(1)$ of Lemma~\ref{lem:subbraidsareconjinv} to $b$, we get that $\ell_{pq}(b)=\ell_{\pi_{b'}(p)\pi_{b'}(q)}(\beta)=0$.
        \end{proof}

        \begin{theorem}\label{thm:perisnonsplit}
            Let $n\geq 3$ and let $b \in B_n$ be a non-trivial periodic braid. Then $b$ is non-split.
        \end{theorem}

        \begin{proof}
            Suppose $b$ is periodic. By definition of a periodic braid, there exists $m \neq 0$ and $k \in \Z$ such that $b^m=\Delta_n^k$. Then $b^{2m}=\Delta^{2k}_n$ is a pure braid. If $k=0$ then $b^m=1$. Since $B_n$ is torsion free, we have that $b=1$, hence $k\neq 0$. Suppose that $b$ is split. Then its power $b^{2m}=\Delta_n^{2k}$ is also split. By lemma~\ref{lem:splitisred}, there exist non-empty sets $L \sqcup R=\{1,\dots,n\}$ with $\ell_{pq}(\Delta_n^{2k})=0$ for all $p \in L$ and $q \in R$. But every pair of strands of $\Delta_n^2$ links exactly once, so $\ell_{pq}(\Delta_n^{2k})=k\neq0$ which is a contradiction. Therefore the braid $b$ is non-split.
        \end{proof}

        \begin{lemma}\label{lem:splitprereqs}
            Let $n\geq 3$ and let $b\in B_n$ be a non-periodic, reducible braid such that the permutation on its endpoints $\pi_b$ is an $n$-cycle. Let $c_1,\dots, c_g$ be the outermost curves of $\text{CRS}(b)$ and $X_k \coloneq P(c_k)$ be the set of punctures enclosed by the curve $c_k$. Then the following are true
            \begin{enumerate}
                \item $b$ permutes $c_1,\dots ,c_g$ and $\pi_b$ permutes $X_1, \dots, X_g$;
                \item $X_1 \sqcup \dots \sqcup X_g=\{1, \dots, n\}$;
                \item for each $1\leq k \leq g$, $\#(X_k)=h$, so $n=gh$, with $g,h \geq 2$;
                \item $b$ permutes $c_1,\dots,c_g$ as a $g$-cycle, and $X_1,\dots,X_g$ are the orbits of $\pi_b^g$;
                \item $b$ is conjugate to a braid $\beta\in B_n$ such that $\text{CRS}(\beta)$ consists of round curves, whose outermost curves are the round curves $C_1,\dots ,C_g$ enclosing $\{(k-1)h+1, \dots ,kh\}$, $1 \leq k \leq g$ and the permutation induced by $\beta_{\text{ext}}\in B_g$ is a $g$-cycle.
            \end{enumerate}
        \end{lemma}

        \begin{proof}
            \begin{enumerate}
                \item Since $b$ preserves $\text{CRS}(b)$ by a homeomorphism of the $n$-punctured disk that fixes the boundary, it induces a permutation on the reduction curves $c_1, \dots, c_g$. It follows that the labelled punctures enclosed by $b(c_k)$ are given by $\pi_b(X_k)$.

                \item Since $b$ is reducible and non-periodic, $\text{CRS}(b)\neq\emptyset$~\cite{BirLubMcCarthy}, so $g\geq1$ and $X_1\cup\dots\cup X_g$ is non-empty. We need to show that every puncture lies in an outermost curve $c_k$. (The $X_k$ are pairwise disjoint by remark~\ref{rem:outercurves}.) Since $\pi_b$ is an $n$-cycle, for any $p,q \in \{1, \dots, n\}$ there exists $j >0$ such that $\pi_b^j(p)=q$. By part $1$, $\pi_b$ permutes $X_1,\dots,X_g$, so $\bigcup X_k$ is invariant under $\pi_b$. Being non-empty, it is all of $\{1,\dots,n\}$.

                \item Let $p \in X_k$ and $q \in X_{k'}$. Let $j>0$ such that $\pi_b^j(p)=q$. Since $\pi_b$ permutes $X_1, \dots ,X_g$, the set $\pi_b^j(X_k)$ is one of $X_1, \dots, X_g$ and it contains $q$. Thus $\pi_b^j(X_k)=X_{k'}$ and $\#(X_k)=\#(X_{k'})=h$. By part $2$, we get $n=gh$. Each $c_k$ is non-degenerate so $2\leq h \leq n-1$. Consequently, $g\geq2$.

                \item Denote by $\tau_b$ the permutation of $\{c_1,\dots,c_g\}$ induced by $b$. By the proof of part $3$, for any $k,k'$ there exists $j>0$ with $\pi_b^j(X_k)=X_{k'}$ so $\tau_b^j(c_k)=c_{k'}$. Thus the powers of $\tau_b$ act transitively on $\{c_1,\dots,c_g\}$, and a permutation whose powers act transitively is a single cycle, so $\tau_b$ is a $g$-cycle. Since $\tau_b^g$ is trivial, thus $\pi_b^g$ maps each set $X_k$ to itself. But $\pi_b^g$ is a power of an $n$-cycle and $n=gh$, so it has exactly $g$ orbits each with $h$ elements. Therefore the sets $X_k$ are the orbits.

                \item By~\cite[section 3]{rootofbraidunique}, there exists $b' \in B_n$ such that $b'(\text{CRS}(b))$ consists of round curves. Let $\beta=\inv{b'}bb'$. By Lemma~\ref{crsispreserved} $\text{CRS}(\beta)=b'(\text{CRS}(b))$, and it consists of round curves. Since $\pi_{\beta}$ is conjugate to $\pi_b$, it is an $n$-cycle and $\beta$ is reducible and non-periodic as $b$. Applying parts~$1$-$4$ for $\beta$, we have that the outermost curves of $\text{CRS}(\beta)$ are disjoint, non-nested and round. Each of them encloses $h$ punctures and together they enclose all the punctures. Since a round curve encloses consecutive punctures, these curves are the round curves $C_1, \dots, C_g$ enclosing $\{(k-1)h+1, \dots ,kh\}$. Thus $\beta$ preserves the set $\{C_1, \dots ,C_g\}$. By part~$4$, $\beta$ permutes these curves as a $g$-cycle. This is the permutation induced by its external braid $\beta_{ext}$.
            \end{enumerate}
        \end{proof}

        \begin{theorem}\label{thm:generalnonsplit}
            Let $n\geq 2$. If a braid $d \in B_n$ induces an $n$-cycle permutation on its endpoints, then $d^m\in B_n$ is non-split for every non-zero $m\in \Z$.
        \end{theorem}

        \begin{proof}
            Let $m\neq 0$. Since every power of a split braid is split and $d^{mn}$ is a power of $d^m$, it suffices to prove the theorem when $n$ divides $m$. Assume $n$ divides $m$ and denote $b=d^m$. Then the braid $b$ is pure because $\pi_b=\pi_d^m$ is the identity. Since $\pi_d$ is an $n$-cycle, $d\neq1$. Since $B_n$ is torsion-free, $b\neq 1$. If $n=2$, then $b$ is non-split because the subgroup $B_2^1$ is trivial. Indeed, it is generated by the generators of $B_2$ except $\sigma_1$ and there is none.

            Let $n\geq 3$ and suppose for contradiction that $b$ is split. By Lemma~\ref{lem:splitisred}, $b$ is reducible. By Theorem~\ref{thm:perisnonsplit}, $b$ is non-periodic. Therefore, $\text{CRS}(b)\neq \emptyset$ and by Lemma~\ref{crsispreserved}, $\text{CRS}(d)=\text{CRS}(d^m)=\text{CRS}(b)$. Hence, $d$ is reducible and non-periodic as well. Let $C_1, \dots, C_g$ be the outermost curves of $\text{CRS}(d)$ enclosing the sets of punctures $X_1, \dots,X_g$ respectively. Since $\pi_d$ is an $n$-cycle, Lemma~\ref{lem:splitprereqs} implies that $X_1 \sqcup \dots \sqcup X_g = \{1, \dots, n\}$, that each $X_k$ has $h$ elements, where $n=gh$ with $g,h \geq 2$. Also, $d$ permutes $C_1, \dots ,C_g$ in a $g$-cycle. If $n$ is prime, this is already a contradiction. Hence $d^g$ maps every curve $C_k$ to itself. Since $g$ divides $n$ and $n$ divides $m$, the braid $b=d^m$ also maps every $C_k$ to itself.

            Since $b$ is split and pure, use Lemma~\ref{lem:splitisred} to obtain a partition $L \sqcup R=\{1, \dots, n\}$ into non-empty sets such that $\ell_{pq}(b)=0$ for all $p \in L$ and $q \in R$; splitting curves $c_L, c_R$ fixed by $b$ where $c_L$ exists only if $\#(L)\geq2$ and $c_R$ only if $\#(R)\geq 2$. Since a splitting curve is also a reduction curve for $b$ and each $C_k$ lies in $\text{CRS}(b)=\text{CRS}(d)$, it follows that each $C_k$ is disjoint from both $c_L$ and $c_R$.

            Now, perform a conjugation to make all these curves round. Since the curves $C_1, \dots ,C_g$ and the splitting curves $c_L,c_R$ form a family of curves preserved by $b$, then by~\cite{BasicresultsBGs}, there exists $\theta \in B_n$ that maps this family to round curves. Let $\beta=\inv{\theta}d\theta$ and replace the curves $C_k, c_L, c_R$ by their images under $\theta$ and replace the sets of punctures $X_k,L,R$ by their images under $\pi_{\theta}$. Then $\beta^m=\inv{\theta}b\theta$ is a pure split braid. By Lemma~\ref{crsispreserved}, $\text{CRS}(\beta^m)=\text{CRS}(\beta)=\theta ( \text{CRS}(d))$. Therefore everything above still holds for $\beta$, that is, the outermost curves of $\text{CRS}(\beta)$ are $C_1,\dots, C_g$, which $\beta$ permutes in a $g$-cycle and $\beta^m$ fixes; the splitting curves $c_L,c_R$ are fixed by $\beta^m$ and disjoint from every $C_k$; and by Lemma~\ref{lem:splitisred}, $\ell_{pq}(\beta^m)=0$ for all $p\in L$ and $q\in R$. In addition, all these curves are now round. Since the curves $C_k$ are paiwise non-nested, each of them encloses $h$ punctures and together they enclose all punctures. Note that they are the round curves around blocks of $h$ consecutive punctures, so we label them $C_1,\dots ,C_g$ from left to right.

            Since each $C_k$ is disjoint from $c_L,c_R$, it follows that the sets $X_k$ and $L$ are disjoint or nested for any $1\leq k \leq g$, whenever $c_L$ exists, and analogous for $R$. Since the curves $C_k$ are non-degenerate and $g\geq 2$, we have that $2\leq h\leq \frac{n}{2}$. If $\#(L)=1$, there is no splitting curve around $L$, so the splitting curve $c_R$ must enclose the rest of the punctures, giving $\#(R)=n-1$. Since $X_k$ and $R$ are disjoint or nested with $\#(X_k)\geq 2 > \#(L)$ and $\#(X_k)=h\leq \frac{n}{2}<n-1=\#(R)$, we get that $X_k\subseteq R$ for every $1\leq k \leq g$. This is a contradiction because $X_1 \cup \dots \cup X_g = \{1,\dots,n\}$, whereas the puncture of $L$ lies in no $X_k$. Similarly, we cannot have that $\#(R)=1$.

            Hence $\#(L),\#(R) \geq 2$, so both splitting curves exist. We show that every $X_k$ is contained in either $L$ or $R$. Since $X_k$ and $L$ are disjoint or nested, it suffices to show that $L\subsetneq X_k$ is impossible. If $L\subsetneq X_k$, then $X_k \not\subseteq R$ since $X_k$ contains $L\neq \emptyset$. Also, $R\not \subseteq X_k$, otherwise $X_k \supseteq L \sqcup R=\{1,\dots,n\}$ but $\#(X_k)=h<n$. Since $X_k$ and $R$ are disjoint or nested, $X_k \cap R= \emptyset$, so $X_k \subseteq L$. This contradicts the fact that $L\subsetneq X_k$. Therefore, every $X_k$ is contained in either $L$ or $R$, that is, every tube is nested in either $c_L$ or $c_R$. Since $c_L, c_R$ are round, each of the sets $L$ and $R$ is a union of consecutive sets $X_k$. 

            Choose $k,k'$ such that $X_k\subseteq L$ and $X_{k'}\subseteq R$ and let $p \in X_k$ and $q\in X_{k'}$. Since $p\in L$ and $q\in R$, by Lemma~\ref{lem:externallinking} we get $\ell_{kk'}(\beta^m_{ext})=\ell_{pq}(\beta^m)=0$. We show that $\ell_{kk'}(\beta^m_{ext})\neq 0$ for all distinct $k,k' \in \{1, \dots,g\}$, which is a contradiction. Recall that $\beta^m_{ext}=(\beta_{ext})^m$ and that $\beta_{ext}$ induces a $g$-cycle because $\beta$ permutes the tubes in a $g$-cycle.

            If $g=2$, then $\beta_{ext}\in B_2$ induces a transposition, so $\beta_{ext}=\sigma_1^{2r+1}$ for some $r\in \Z$ and $\ell_{12}(\beta^m_{ext})=\frac{(2r+1)m}{2}\neq 0.$

            If $g\geq 3$, then $\beta_{ext}$ is either periodic or pseudo-Anosov by Theorem~\ref{thm:externalnielsen}. Since $g\geq 3$, one of $L$ or $R$, say $L$, is the union of $l$ consecutive sets $X_a,\dots ,X_{a+l-1}$, with $2\leq l\leq g-1$. This means $c_L$ contains the $l$ tubes $C_a,\dots , C_{a+l-1}$ nested inside. The curvs $C_1,\dots , C_g, c_L$ and $c_R$ are round, pairwise disjoint and each of them is fixed by $\beta^m$. By~\cite{BasicresultsBGs}, $\beta^m$ can be drawn so that the disks bounded by these round curves sweep out tubes and nested curves sweep out nested tubes. Collapsing the tubes of $C_1, \dots , C_g$ to single strands gives the external braid $\beta^m_{ext}$ in which the strands $a, \dots, a+l-1$ run inside the tube swept out by $c_L$. Hence $\beta^m_{ext}$ fixes the round curve $\overline{c}_L$ enclosing the punctures $a,\dots,a+l-1$ of the disk $D_g$ with $g$ punctures. This curve $\overline{c}_L$ is non-degenerate because $2\leq l\leq g-1$. If $\beta_{ext}$ were pseudo-Anosov, then so would be $\beta^m_{ext}$ by Lemma~\ref{lem:NTtypeofpowers}. This is impossible because $\beta^m_{ext}$ fixes $\overline{c}_L$. Therefore $\beta_{ext}$ is periodic, so $\beta^N_{ext}=\Delta^M_g$ for some $N\geq 1$ and $M\in \Z$. If $M=0$, then $\beta^N_{ext}=1$. Since $B_g$ is torsion-free, $\beta_{ext}=1$. This is not possible because $\beta_{ext}$ induces a $g$-cycle on its endpoints (tubes). Therefore $M\neq 0$ and 
            \[
                2N\ell_{kk'}(\beta^m_{ext}) = \ell_{kk'}(\beta^{2Nm}_{ext}) = \ell_{kk'}(\Delta^{2Mm}_g)=Mm\neq0.
            \]
            In both cases $g=2$ and $g\geq 3$, we have that $\ell_{kk'}(\beta^m_{ext})\neq 0$. This is a contradiction, therefore $d^m$ is non-split.         
        \end{proof}

        \begin{corollary}\label{cor:SDBarenonsplit}
            Special diagonal braids on at least two strands are non-split.
        \end{corollary}

        \begin{proof}
            Let $b=d^n \in B_n$ be a special diagonal braid on $n$ strands with $d=\sigsi{1}\dots \sigsi{n-1}$. The strand of $d$ starting at position $1$ ends at position $n$ and every other strand moves exactly one position to the left, so $\pi_d=(1~n~n-1~\dots~2)$ is an $n$-cycle (see Lemma~\ref{lem:diagstrandscrosstwice}). Therefore by Theorem~\ref{thm:generalnonsplit}, we have that $d^n$ is non-split.
        \end{proof}

   \bibliographystyle{amsplain}
   \bibliography{references}
\end{document}